\documentclass[11pt,a4paper]{article}
\usepackage[margin=25mm,top=24mm,bottom=24mm,headheight=14pt]{geometry}
\usepackage[T1]{fontenc}
\usepackage{amsmath,amsfonts,amssymb,amsthm,mathrsfs,lmodern,microtype,needspace}
\usepackage{xcolor}
\definecolor{citelink}{RGB}{19,72,105}
\usepackage[colorlinks=true,allcolors=citelink,bookmarksnumbered=true,
 pdftitle={Optimal Location of a Point Degeneracy for the First Dirichlet Eigenvalue},
 pdfauthor={Dong-Hui Yang}]{hyperref}
\numberwithin{equation}{section}
\newtheorem{theorem}{Theorem}[section]
\newtheorem{proposition}[theorem]{Proposition}
\newtheorem{lemma}[theorem]{Lemma}
\newtheorem{corollary}[theorem]{Corollary}
\theoremstyle{definition}

\theoremstyle{remark}
\newtheorem{remark}[theorem]{Remark}
\newtheorem{question}[theorem]{Question}

\DeclareMathOperator*{\argmin}{arg\,min}
\DeclareMathOperator*{\argmax}{arg\,max}
\DeclareMathOperator{\dist}{dist}
\DeclareMathOperator{\supp}{supp}
\DeclareMathOperator{\Div}{div}

\newcommand{\Om}{\Omega}

\newcommand{\al}{\alpha}
\newcommand{\be}{\beta}
\newcommand{\e}{\epsilon}
\newcommand{\de}{\delta}
\newcommand{\ga}{\gamma}

\newcommand{\vp}{\varphi}
\newcommand{\pt}{\partial}
\newcommand{\De}{\Delta}
\newcommand{\iy}{\infty}
\newcommand{\ra}{\rightarrow}
\newcommand{\ts}{\times}

\newcommand{\df}{\,\mathrm{d}}
\newcommand{\f}{\frac}
\newcommand{\mc}{\mathcal}

\newcommand{\mb}{\mathbb}

\newcommand{\wh}{\widehat}

\newcommand{\ol}{\overline}
\newcommand{\hra}{\hookrightarrow}

\newcommand{\R}{\mathbb{R}}

\newcommand{\la}{\lambda}

\DeclareMathOperator{\diam}{diam}

\allowdisplaybreaks[2]

\title{\bfseries Optimal Location of a Point Degeneracy\\
for the First Dirichlet Eigenvalue}
\author{Dong-Hui Yang\thanks{Email: donghyang@outlook.com.}\\[2mm]
	\small School of Mathematics and Statistics, Central South University\\
	\small Changsha 410075, P. R. China}
\date{}

\begin{document}
\maketitle
\vspace{-1.8em}

\begin{abstract}
We study the first Dirichlet eigenvalue of
$-\Div(|x-a|^\al\nabla u)$ as the degeneracy point $a$ moves in
the closure of a fixed bounded connected domain $\Om\subset\R^N$,
where $N\geq2$ and $0<\al<2$.
Although the diffusion vanishes at only one point, moving that point
changes the coefficient throughout the domain and can change the
energy space. We prove continuity up to the boundary and smooth
dependence on interior positions. On every convex domain, a weighted
barycenter of the gradient energy gives a direction of strict decrease
at each boundary point. A sharp volume bound with its equality case
identifies the center of a ball as the unique minimizer.
For every admissible $N$ and $\al$, we also construct a smooth
connected nonconvex domain on which every maximizer is interior.
A weighted estimate for eigenfunctions yields a volume formula for
the position derivative and local error bounds for uniformly elliptic
regularizations. On an interval, for $1\leq\al<2$, the two sides of
the degeneracy point decouple, and the midpoint is the unique maximizer.
\end{abstract}

\noindent\textbf{Keywords.} First Dirichlet eigenvalue, optimal location,
interior point degeneracy, weighted Hardy inequality, weighted
rearrangement, Hadamard formula.

\smallskip
\noindent\textbf{2020 Mathematics Subject Classification.}
Primary 35J70, 35P15. Secondary 49Q10, 47A55.

\begingroup
\small
\setcounter{tocdepth}{1}
\endgroup

\section{Introduction}\label{S1}

Consider a medium in which the diffusivity vanishes at a single point
and grows as a power of the distance from that point. Where should
the point be placed to make heat decay as slowly as possible under
a homogeneous Dirichlet condition? Can the fastest decay also occur
at an interior position? Both questions concern the first eigenvalue,
which determines the decay rate of the slowest mode. A change in the
value of the diffusivity at one point leaves every Rayleigh quotient
unchanged. Translating the power law decreases the diffusivity on one
side of the perpendicular bisector of the two positions and increases
it on the other. Thus the effect on the first eigenvalue depends on the
distribution of the gradient energy.

\paragraph{The position problem.}
Let $\Om\subset\R^N$ be a bounded connected domain, $N\geq2$, and
let $0<\al<2$. For $a\in\ol\Om$ we consider
\begin{equation}\label{12.15.1}
 \begin{cases}
 -\Div\bigl(|x-a|^\al\nabla u\bigr)=\la(\Om;a)u,&x\in\Om,\\
 u=0,&x\in\pt\Om .
 \end{cases}
\end{equation}
Write $w_a(x)=|x-a|^\al$ and $\mc A_a u=-\Div(w_a\nabla u)$.
We impose the Dirichlet condition by closing $C_0^\iy(\Om)$ in
the norm determined by the $L^2$ mass and the weighted energy
$q_a(u)=\int_\Om w_a|\nabla u|^2\df x$. Denote the resulting
space by $V_a$, as in Section~\ref{S2}. The first eigenvalue is
\begin{equation}\label{12.15.2}
 \la_1(\Om;a)=\inf_{0\neq u\in V_a}
 \f{\int_\Om w_a|\nabla u|^2\df x}{\int_\Om |u|^2\df x}.
\end{equation}
Keeping $\Om$ and $\al$ fixed, we seek the values and the positions
that attain
\begin{equation}\label{12.15.3}
 \la_*(\Om):=\inf_{a\in\ol\Om}\la_1(\Om;a),\quad
 \la^*(\Om):=\sup_{a\in\ol\Om}\la_1(\Om;a).
\end{equation}
Including boundary positions lets us compare an interior loss of
ellipticity with one at the Dirichlet boundary. Section~\ref{S8}
treats the interval separately.

\paragraph{From shape optimization to optimal placement.}
In 1877 Rayleigh conjectured that a circular membrane has the lowest
fundamental frequency among homogeneous membranes of given area
and tension \cite{Rayleigh}. The proofs of Faber and Krahn in the
1920s \cite{Faber,Krahn} established the planar case of the inequality
now bearing their names. The sharp quantitative form of Brasco,
De Philippis and Velichkov \cite{BDPV} bounds the spectral deficit
from below in terms of the squared Fraenkel asymmetry. That asymmetry
allows arbitrary translations of the comparison ball. In
\eqref{12.15.3}, even a ball has a distinguished center relative to
the coefficient, and moving $a$ leaves the shape of $\Om$ unchanged.

A classical placement problem asks where to put a Dirichlet obstacle
inside a fixed container. Hersch \cite{Hersch} proved that concentric
circles maximize the first eigenvalue in the planar annular problem.
Harrell, Kr\"oger and Kurata \cite{HKK} studied the placement of an
obstacle or a potential well by combining domain variation and
reflection. Kesavan \cite{Kesavan} treated a spherical obstacle in a
ball, and El Soufi and Kiwan \cite{ElSoufiKiwan} studied the orientation
of obstacles with dihedral symmetry. For a nonlocal analogue,
Ashok Kumar and Biswas \cite{KB} proved
strict decrease of the first $q$-eigenvalue of the fractional
$p$-Laplacian as the inner ball moves outward. The concentric
configuration in the Dirichlet obstacle problem maximizes the first
eigenvalue. In \eqref{12.15.1} the center of a ball minimizes it.

A second line of work optimizes the distribution of material within a
fixed domain. Cox and Lipton \cite{CoxLipton} considered two-phase
conductors, and Casado-D\'iaz \cite{CasadoDiaz} studied maximization
of the first eigenvalue for a two-phase material. For composite
membranes, Chanillo et al.\ \cite{Chanillo} showed that an optimal
configuration can break the symmetry of the domain. Here a single
vector $a$ prescribes the entire conductivity profile. For every $t>0$ we have
$\{x\in\Om:w_a(x)<t\}=\Om\cap B(a;t^\f{1}{\al})$.

\paragraph{Moving singularities and degenerate diffusion.}
The position of a single point is also a spectral parameter for
point interactions. Exner and Mantile \cite{ExnerMantile} studied
the optimal location of a point interaction in a bounded region.
Lotoreichik and Michelangeli \cite{Lotoreichik} proved a
Faber-Krahn inequality with a centered point interaction in
dimensions two and three. For planar Aharonov-Bohm operators,
Bonnaillie-No\"el et al.\ \cite{AB} analyzed how the spectrum depends
on the magnetic pole. For half-integer circulation, Abatangelo and
Felli \cite{AF} described the splitting of double eigenvalues as the
pole moves away from the center of a disk. In \eqref{12.15.1} the first
eigenvalue remains simple for $N\geq2$. The coefficient that vanishes
at $a$ belongs to the principal part. All directions of diffusion weaken at the same rate
near $a$, the mass is measured by Lebesgue measure, and no internal
Dirichlet boundary is introduced.

Weighted elliptic regularity and weighted interpolation inequalities
provide a framework for this loss of ellipticity
\cite{CKN,FKS,MihailescuRepovs2011}. For a fixed interior point,
recent work has addressed Carleman estimates and parabolic control
\cite{Wu}, elliptic approximation and weak unique continuation
\cite{Wu1}, and strong unique continuation \cite{YWG}.
For Grushin operators, Lamberti, Luzzini and Musolino \cite{LLM}
obtained shape derivatives under admissible domain perturbations.
Here the outer boundary stays fixed, and the zero of the translated
weight can approach that boundary. This requires estimates that remain valid
as the distance from $a$ to $\pt\Om$ tends to zero.

On an interval the location of a degeneracy has also been studied
as an unknown in inverse parabolic problems \cite{CDD,CDY}.
For $1\leq\al<2$, the one-sided Bessel spectrum is given in
\cite{CannarsaStrong} and the splitting at the midpoint in \cite{CFM}.
Cannarsa, Danesi and Doubova \cite{CDD} gave the two spectral
families for a variable interior point of the unit interval.
We use this spectral description to compare all positions, including
the endpoints, under the energy interpretation of the boundary
condition. The contrast with higher dimensions depends on a geometric
fact. Removing a point disconnects an interval, whereas the punctured
domain remains connected for $N\geq2$.

\paragraph{Main results and methods.}
Two estimates explain why the location of an isolated degeneracy can
be studied on the whole of $\ol\Om$. First, the mass of a function
of bounded energy in $B(a;\rho)$ is $O(\rho^{2-\al})$, uniformly in
$a$. This is the compactness estimate behind continuity and attainment
of both extrema in Theorem~\ref{12.15.T1}. At $\al=2$ a rescaled
bump can concentrate with bounded energy. Second, the eigenvalue
equation gives the stronger estimate
\begin{equation*}
 M_a=\int_\Om |x-a|^{\al-2}|\nabla u_a|^2\df x<\iy
\end{equation*}
for normalized first eigenfunctions at interior points and at
boundary points admitting a supporting hyperplane. At such a
boundary point we gain the angular
Poincar\'e constant $N-1$ on a hemisphere. At an interior point we estimate the spherical mean and
its orthogonal complement separately.

The same measure determines both a descent direction and the first variation.
Let
$b_a$ be the barycenter of the probability measure
$M_a^{-1}|x-a|^{\al-2}|\nabla u_a|^2\df x$, as in
\eqref{12.15.23}. In a convex domain, $b_a\in\Om$. From any
$a\in\pt\Om$, every point of the segment $(a,b_a]$ gives a strictly
smaller first eigenvalue than $a$ (Theorem~\ref{12.15.T2}).
At an interior point the same barycenter appears in the identity
\begin{equation*}
 \nabla_a\la_1(\Om;a)=\al M_a(a-b_a).
\end{equation*}
We prove smoothness by a change of variables that fixes a neighborhood
of the degeneracy in translated coordinates. This also gives a
Hadamard boundary formula when $\pt\Om$ is of class $C^2$
(Proposition~\ref{12.15.P2} and Corollary~\ref{12.16.C1}).

The two optimization problems have different geometric answers.
For a bounded Lipschitz domain $D$ and $a\in\ol D$, weighted
rearrangement \cite{AlvinoEtAl2017} yields the sharp inequality
\begin{equation*}
 \la_1(D;a)\geq C_{N,\al}\left(\f{\omega_N}{|D|}\right)^{\f{2-\al}{N}},
 \quad \omega_N=|B_1(0)|.
\end{equation*}
Theorem~\ref{12.16.T1} specifies $C_{N,\al}$ and shows that equality
holds precisely for a ball centered at $a$. For maximization, we
join a small central ball to larger surrounding balls by thin tubes.
At the origin the limiting eigenvalue is determined by the outer
balls. Every boundary position is closer than the origin to at least one
outer center, by a uniform margin. The resulting comparison yields
$\la_1(\Om;0)>\max_{a\in\pt\Om}\la_1(\Om;a)$ (Theorem~\ref{12.17.T1}). Thus smoothness
and connectedness alone cannot force a maximum onto the boundary.

Finally, the uniformly elliptic approximation in Section~\ref{S9}
preserves both optimal values in the limit. On compact subsets of
$\Om$, the errors in the eigenvalue and its position gradient are
$O(\e^2)$ and $O(\e)$, respectively. Section~\ref{S10} discusses
maximization on convex domains and quantitative stability of
minimizing positions.

\section{Preliminaries}\label{S2}

Fix $a\in\ol\Om$ and write $w=w_a=|x-a|^\al$. We work with real-valued
functions. Define
\begin{equation*}
 \wh H^1(\Om;w)
 =\left\{u\in L^2(\Om)\cap W^{1,1}_{\rm loc}(\Om)\colon
       \int_\Om w|\nabla u|^2\df x<+\iy\right\},
\end{equation*}
where $\nabla u$ is the distributional gradient. The inner product
and norm are
\begin{equation*}
 (u,v)_{\wh H^1(\Om;w)}
 =\int_\Om(uv+w\nabla u\cdot\nabla v)\df x,\quad
 \|u\|_{\wh H^1(\Om;w)}=(u,u)_{\wh H^1(\Om;w)}^\f{1}{2}.
\end{equation*}
With closures taken in this norm, set
\begin{equation*}
 H^1(\Om;w)=\ol{C^\iy(\Om)\cap\wh H^1(\Om;w)},\quad
 V_a:=H_0^1(\Om;w)=\ol{C_0^\iy(\Om)} .
\end{equation*}
For $u,v\in V_a$ write
\begin{equation*}
 q_a(u,v)=\int_\Om w\nabla u\cdot\nabla v\df x,\quad
 q_a(u)=q_a(u,u).
\end{equation*}
Since $\al<N$, we have $w^{-1}\in L^1_{\rm loc}(\R^N)$.
If $(u_n)$ is Cauchy in $\wh H^1(\Om;w)$, then $u_n\ra u$ and
$w^\f{1}{2}\nabla u_n\ra G$ in the respective $L^2$ spaces.
By Cauchy-Schwarz, $\nabla u_n\ra w^{-\f{1}{2}}G$ in $L^1_{\rm loc}(\Om)$,
so $\nabla u=w^{-\f{1}{2}}G$. Thus $\wh H^1(\Om;w)$ and its two closed
subspaces above are Hilbert spaces. Boundedness of $w$ gives
$H_0^1(\Om)\subset V_a$ by density.

\begin{remark}\label{12.15.R1}
The dependence of the energy space on an interior point is genuine.
Fix $a\in\Om$, take $\chi\in C_0^\iy(\Om)$ equal to one near $a$, and let
\begin{equation*}
 u(x)=\chi(x)|x-a|^{-\ga},\quad
 \f{N-2}{2}<\ga<\f{N+\al-2}{2}.
\end{equation*}
Then $u\in L^2(\Om)$ since $2\ga<N$. Let $\zeta_\rho$ be a smooth
cutoff equal to zero on $B(a;\rho)$ and one outside $B(a;2\rho)$,
with $0\leq\zeta_\rho\leq1$ and $|\nabla\zeta_\rho|\leq C\rho^{-1}$.
Integration in polar coordinates gives
\begin{equation*}
 \int_\Om w_a|\nabla(u-\zeta_\rho u)|^2\df x
 \leq C\rho^{N+\al-2-2\ga}\ra0 \text{ as }\rho\downarrow0 .
\end{equation*}
Since $\zeta_\rho u\ra u$ in $L^2(\Om)$, we have $u\in V_a$. Its unweighted gradient is not square integrable
near $a$, so $u\notin V_b$ for any $b\in\ol\Om-\{a\}$.
Thus $w_b\ra w_a$ uniformly as $b\ra a$, yet the form domains
are distinct.
\end{remark}

\Needspace{7\baselineskip}
A uniform Hardy inequality controls the mass near the degeneracy point,
including when it approaches the boundary.
\begin{lemma}\label{12.15.L1}
For every $a\in\ol\Om$ and $u\in V_a$,
\begin{equation}\label{12.15.4}
 \f{(N+\al-2)^2}{4}\int_\Om |x-a|^{\al-2}u^2\df x\leq q_a(u),
 \quad
 \int_\Om u^2\df x\leq
 \f{4(\diam\Om)^{2-\al}}{(N+\al-2)^2}q_a(u).
\end{equation}
Moreover, for every $\rho>0$,
\begin{equation}\label{12.15.5}
 \int_{\Om\cap B(a;\rho)}u^2\df x
 \leq\f{4\rho^{2-\al}}{(N+\al-2)^2}q_a(u).
\end{equation}
\end{lemma}

\begin{proof}
First extend $u\in C_0^\iy(\Om)$ by zero to $\R^N$ and put $r=|x-a|$.
Since $\Div(r^{\al-2}(x-a))=(N+\al-2)r^{\al-2}$ away from $a$,
integration by parts gives
\begin{equation*}
 \begin{aligned}
 (N+\al-2)\int_\Om r^{\al-2}u^2\df x
 &=-2\int_\Om r^{\al-2}u\, (x-a)\cdot\nabla u\df x\leq 2\left(\int_\Om r^{\al-2}u^2\df x\right)^\f{1}{2}q_a(u)^\f{1}{2}.
 \end{aligned}
\end{equation*}
Indeed, after excising $B(a;\eta)$ the inner boundary term is
$O(\eta^{N+\al-2})$, which vanishes as $\eta\downarrow0$.
This proves the first estimate in \eqref{12.15.4} for smooth test
functions. For $u\in V_a$, take approximants converging in the form
norm and, along a subsequence, almost everywhere. Fatou's lemma gives
the same estimate for $u$. Writing $u^2=r^{2-\al}r^{\al-2}u^2$ and
bounding $r$ by $\diam\Om$ on $\Om$ or by $\rho$ on $\Om\cap B(a;\rho)$
proves the other two estimates.
\end{proof}

\begin{remark}\label{12.15.R2}
For the whole-space Hardy inequality with the same weight in dimensions
$N\geq3$, see \cite[Eq.~(1.4)]{MihailescuRepovs2011}. The proof above
also covers $N=2$. The constants are independent of $a$, so
$\|u\|_{V_a}:=q_a(u)^\f{1}{2}$ is uniformly equivalent to the norm inherited
from $\wh H^1(\Om;w)$.
\end{remark}

\Needspace{7\baselineskip}
The factor $\rho^{2-\al}$ in \eqref{12.15.5} allows us to recover
compactness from the usual Rellich theorem away from $a$.
\begin{lemma}\label{12.15.L2}
For each fixed $a\in\ol\Om$, the embedding $V_a\hra L^2(\Om)$ is compact.
\end{lemma}

\begin{proof}
Take the cutoff $\zeta_\rho$ of Remark~\ref{12.15.R1}, now for
$a\in\ol\Om$. Since $w\geq\rho^\al$
on the support of $\zeta_\rho$, multiplication by $\zeta_\rho$ maps
$V_a$ continuously into $H_0^1(\Om)$ by density. It is therefore
compact as a map into $L^2(\Om)$. By \eqref{12.15.5},
\begin{equation*}
 \|u-\zeta_\rho u\|_{L^2(\Om)}^2\leq C\rho^{2-\al}q_a(u).
\end{equation*}
Thus these compact maps converge in operator norm to the embedding.
\end{proof}

\begin{remark}\label{12.15.R3}
By \eqref{12.15.4} and the Lax-Milgram theorem, the solution operator
$f\mapsto u$ defined by $q_a(u,v)=(f,v)_{L^2(\Om)}$ for all $v\in V_a$
is bounded from $L^2(\Om)$ into $V_a$. As an operator on $L^2(\Om)$
it is compact, self-adjoint, positive and injective. Its spectral
decomposition yields a complete orthonormal family of eigenfunctions
of \eqref{12.15.1}, with eigenvalues
$0<\la_1(\Om;a)\leq\la_2(\Om;a)\leq\cdots\ra+\iy$ counted with multiplicity.
\end{remark}

\Needspace{7\baselineskip}
For the optimization problem we need compactness along sequences
whose degeneracy points also vary.
\begin{lemma}\label{12.15.L3}
Suppose $a_n\in\ol\Om$, $a_n\ra a$, and $u_n\in V_{a_n}$ satisfy
\begin{equation}\label{12.15.6}
 \sup_{n\geq1}q_{a_n}(u_n)<+\iy .
\end{equation}
Then there are a subsequence $(u_{n_j})$ and $u\in V_a$ such that
\begin{equation}\label{12.15.7}
 u_{n_j}\ra u \text{ strongly in }L^2(\Om),\quad
 q_a(u)\leq\liminf_{n\ra\iy}q_{a_n}(u_n).
\end{equation}
\end{lemma}

\begin{proof}
Pass to a subsequence realizing the lower limit of the energies
and retain the index $n$. With $\zeta_\rho$ centered at $a$ as in
Lemma~\ref{12.15.L2}, set
\begin{equation*}
 d_n=|a_n-a|,\quad \rho_n=2d_n+\f1n,\quad v_n=\zeta_{\rho_n}u_n .
\end{equation*}
On $\Om- B(a;\rho_n)$ we have
$|x-a_n|\geq\f{1}{2} |x-a|\geq\f{1}{2}\rho_n$, so $v_n\in H_0^1(\Om)\subset V_a$
by density. Since $B(a;2\rho_n)\subset B(a_n;3\rho_n)$,
\eqref{12.15.5} and \eqref{12.15.6} give
\begin{equation*}
 \|u_n-v_n\|_{L^2(\Om)}^2
 \leq\int_{\Om\cap B(a;2\rho_n)}u_n^2\df x
 \leq C\rho_n^{2-\al}\ra0 .
\end{equation*}
Using the same mass estimate for the cutoff term, we obtain
\begin{equation*}
 q_a(v_n)\leq 2^{1+\al}q_{a_n}(u_n)
 +C\rho_n^{\al-2}\int_{\Om\cap B(a;2\rho_n)}u_n^2\df x\leq C .
\end{equation*}
Thus a further subsequence converges weakly in $V_a$ and strongly in
$L^2(\Om)$ to some $u\in V_a$ by Lemma~\ref{12.15.L2}. In particular,
$u_n\ra u$ in $L^2(\Om)$ along this subsequence.

Fix $\rho>0$ and put $\Om_\rho=\Om-\ol{B(a;\rho)}$.
For large $n$, $v_n=u_n$ on $\Om_\rho$ and
$|x-a_n|\geq(1-d_n\rho^{-1})|x-a|$ there. Weak lower semicontinuity gives
\begin{equation*}
 \int_{\Om_\rho}|x-a|^\al|\nabla u|^2\df x
 \leq\liminf_{n\ra\iy}\int_{\Om_\rho}|x-a|^\al|\nabla v_n|^2\df x
 \leq\liminf_{n\ra\iy}\left(1-d_n\rho^{-1}\right)^{-\al}q_{a_n}(u_n).
\end{equation*}
The last expression is the lower limit of the original energies.
Letting $\rho\downarrow0$ proves \eqref{12.15.7} by monotone convergence.
\end{proof}

\section{Existence of optimal positions}\label{S3}

\Needspace{7\baselineskip}
Simplicity selects a unique normalized nonnegative eigenfunction at
each position, and the bounds below control its energy uniformly.
\begin{proposition}\label{12.15.P1}
For every $a\in\ol\Om$, the infimum in \eqref{12.15.2} is attained by
a nonnegative function $u_a\in V_a$ with $\|u_a\|_{L^2(\Om)}=1$ satisfying
\begin{equation}\label{12.15.8}
 q_a(u_a,v)=\la_1(\Om;a)\int_\Om u_av\df x,\quad v\in V_a.
\end{equation}
The first eigenvalue $\la_1(\Om;a)$ is simple, and $u_a$ is the unique
nonnegative normalized first eigenfunction. It is smooth and strictly
positive in $\Om-\{a\}$. Moreover,
\begin{equation}\label{12.15.9}
 \f{(N+\al-2)^2}{4(\diam\Om)^{2-\al}}
 \leq\la_1(\Om;a)\leq(\diam\Om)^\al\mu_1(\Om),
\end{equation}
where $\mu_1(\Om)$ is the first eigenvalue of the Dirichlet Laplacian.
\end{proposition}

\begin{proof}
By Lemmas~\ref{12.15.L1} and~\ref{12.15.L2}, an $L^2$-normalized
minimizing sequence has a subsequence converging weakly in $V_a$
and strongly in $L^2(\Om)$. The limit has unit norm and minimizes
the energy by weak lower semicontinuity.

For $u\in V_a$, the functions $\sqrt{u^2+\e^2}-\e$ belong to $V_a$
by smooth approximation and the chain rule. As $\e\downarrow0$,
they converge to $|u|$ in $V_a$ by dominated convergence. Since
$\nabla u=0$ almost everywhere on $\{u=0\}$, we have $q_a(|u|)=q_a(u)$.
Hence one may choose a nonnegative minimizer $u_a$. The Euler-Lagrange
equation is \eqref{12.15.8}. The lower bound in \eqref{12.15.9} follows
from \eqref{12.15.4}. Testing with a first Dirichlet eigenfunction of
the Laplacian and using $w_a\leq(\diam\Om)^\al$ gives the upper bound.

Since $N\geq2$ and $\Om$ is connected, $\Om-\{a\}$ is connected.
On this set the operator is locally uniformly elliptic. Interior
regularity and the strong maximum principle imply that each nonzero
nonnegative first eigenfunction is smooth and strictly positive there.
If a first eigenfunction $v$ changed sign, testing its equation with
$v^\pm=\max\{\pm v,0\}\in V_a$ would give
$q_a(v^\pm)=\la_1(\Om;a)\|v^\pm\|_{L^2(\Om)}^2$.
Both parts would be positive on $\Om-\{a\}$, contradicting
$v^+v^-=0$. A first eigenspace of dimension greater than one would
contain a nonzero function orthogonal to $u_a$ in $L^2(\Om)$, which
would change sign. This proves simplicity and uniqueness.
\end{proof}

\Needspace{7\baselineskip}
Continuity up to the boundary ensures that both placement problems
admit optimizers.
\begin{theorem}\label{12.15.T1}
For a bounded connected domain $\Om\subset\R^N$, $N\geq2$ and
$0<\al<2$, the map $a\mapsto\la_1(\Om;a)$ is continuous on $\ol\Om$.
Consequently, both extrema in \eqref{12.15.3} are attained.
\end{theorem}

\begin{proof}
Let $a_n\in\ol\Om$ and $a_n\ra a$. For every $0\ne v\in C_0^\iy(\Om)$,
\begin{equation*}
 \limsup_{n\ra\iy}\la_1(\Om;a_n)
 \leq\lim_{n\ra\iy}\f{q_{a_n}(v)}{\|v\|_{L^2(\Om)}^2}
 =\f{q_a(v)}{\|v\|_{L^2(\Om)}^2}.
\end{equation*}
Taking the infimum over this common class of test functions and using
density in $V_a$ gives
\begin{equation}\label{12.15.10}
 \limsup_{n\ra\iy}\la_1(\Om;a_n)\leq\la_1(\Om;a).
\end{equation}
Conversely, the normalized first eigenfunctions $u_n=u_{a_n}$ satisfy
$q_{a_n}(u_n)=\la_1(\Om;a_n)\leq(\diam\Om)^\al\mu_1(\Om)$ by
\eqref{12.15.9}. Lemma~\ref{12.15.L3} yields $u\in V_a$ with
$\|u\|_{L^2(\Om)}=1$ and
\begin{equation}\label{12.15.11}
 \la_1(\Om;a)\leq q_a(u)
 \leq\liminf_{n\ra\iy}q_{a_n}(u_n)
 =\liminf_{n\ra\iy}\la_1(\Om;a_n).
\end{equation}
Equations \eqref{12.15.10} and \eqref{12.15.11} prove continuity.
Compactness of $\ol\Om$ now gives both extrema.
\end{proof}

\Needspace{7\baselineskip}
The convergence of the ground states also controls the weighted
gradients that enter the energy.
\begin{corollary}\label{12.15.C1}
If $a_n\in\ol\Om$ and $a_n\ra a$, the nonnegative normalized first
eigenfunctions satisfy
\begin{align}
 u_{a_n}&\ra u_a \text{ strongly in }L^2(\Om),\label{12.15.12}\\
 |x-a_n|^{\f{\al}{2}}\nabla u_{a_n}
 &\ra |x-a|^{\f{\al}{2}}\nabla u_a \text{ strongly in }[L^2(\Om)]^N.\label{12.15.13}
\end{align}
\end{corollary}
\begin{proof}
By Lemma~\ref{12.15.L3} and Theorem~\ref{12.15.T1}, every subsequence
has a further subsequence converging in $L^2(\Om)$ to a normalized
nonnegative minimizer at $a$. Proposition~\ref{12.15.P1} identifies
this limit with $u_a$, which proves \eqref{12.15.12}.

Put  $G_n=|x-a_n|^\f{\al}{2}\nabla u_{a_n}$. Since
$\|G_n\|_2^2=\la_1(\Om;a_n)$, this sequence is bounded in $[L^2(\Om)]^N$.
For each $\Phi\in C_0^\iy(\Om-\{a\};\R^N)$, integration by
parts for large $n$ gives
\begin{equation*}
 \int_\Om G_n\cdot\Phi\df x
 =-\int_\Om u_{a_n}\Div(|x-a_n|^\f{\al}{2}\Phi)\df x
 \ra\int_\Om |x-a|^\f{\al}{2}\nabla u_a\cdot\Phi\df x.
\end{equation*}
These tests are dense in $[L^2(\Om)]^N$, so the convergence is weak in
that space. The norms converge by Theorem~\ref{12.15.T1}, proving
\eqref{12.15.13}.
\end{proof}

\begin{remark}\label{12.15.R4}
For $a\in\Om$ choose $\varphi\in C_0^\iy(B(0;1))$ with
$\|\varphi\|_2=1$. For small $\rho>0$ let
$u_\rho(x)=\rho^{-\f{N}{2}}\varphi((x-a)\rho^{-1})$. Then
\begin{equation*}
 \|u_\rho\|_{L^2(\Om)}=1,\quad
 q_a(u_\rho)=\rho^{\al-2}
 \int_{B(0;1)}|y|^\al|\nabla\varphi(y)|^2\df y .
\end{equation*}
The energy diverges as $\rho\downarrow0$ for $\al<2$. At $\al=2$
the same sequence has bounded energy and converges almost everywhere
to zero while retaining unit $L^2$ norm. Thus the corresponding form
completion at $\al=2$ no longer embeds compactly into $L^2(\Om)$.
\end{remark}

\Needspace{12\baselineskip}
\section{Exclusion of boundary minimizers in convex domains}\label{S4}

\Needspace{7\baselineskip}
At a supporting hyperplane the angular Dirichlet condition improves
the Hardy constant by $N-1$.
\begin{lemma}\label{12.15.L4}
Let $\Om$ be a bounded open set and $a\in\pt\Om$. Suppose
$\Om\subset H$ for an open half-space $H$ with $a\in\pt H$. Set
\begin{equation*}
 K=\f{(N+\al-2)^2}{4}+N-1.
\end{equation*}
Then
\begin{equation}\label{12.15.14}
 K\int_\Om |x-a|^{\al-2}|v|^2\df x
 \leq\int_\Om |x-a|^\al|\nabla v|^2\df x,\quad v\in V_a .
\end{equation}
\end{lemma}

\begin{proof}
By a translation and a rotation, assume that $a=0$ and
$\Om\subset H=\R_+^N:=\{x\in\R^N\colon x_N>0\}$.
Extend $v\in C_0^\iy(\Om)$ by zero to $\R_+^N$.
On the hemisphere $\mb S_+^{N-1}=\{\omega\in\mb S^{N-1}\colon\omega_N>0\}$,
the Dirichlet Poincar\'e inequality reads
\begin{equation}\label{12.15.15}
 \int_{\mb S_+^{N-1}}|\nabla_{\mb S}\psi|^2\df\omega
 \geq(N-1)\int_{\mb S_+^{N-1}}|\psi|^2\df\omega,\quad
 \psi\in H_0^1(\mb S_+^{N-1}).
\end{equation}
Indeed, $z(\omega)=\omega_N$ is positive in the hemisphere and
satisfies $-\Delta_{\mb S}z=(N-1)z$ there, with zero boundary values.
For $\psi\in C_0^\iy(\mb S_+^{N-1})$ integration by parts gives
\begin{equation*}
 \int_{\mb S_+^{N-1}}\bigl(|\nabla_{\mb S}\psi|^2-(N-1)|\psi|^2\bigr)\df\omega
 =\int_{\mb S_+^{N-1}}z^2\left|\nabla_{\mb S}\left(\f{\psi}{z}\right)\right|^2
   \df\omega\geq0 .
\end{equation*}
Density gives \eqref{12.15.15}. In polar coordinates $x=r\omega$,
\begin{equation}\label{12.15.16}
 |\nabla v|^2=|\pt_r v|^2+r^{-2}|\nabla_{\mb S}v|^2 .
\end{equation}
For $s=N+\al-2$ and $f\in C_0^\iy(0,+\iy)$, integration by parts yields
\begin{equation*}
 0\leq\int_0^\iy r^{s+1}\left|f'+\f{s}{2r}f\right|^2\df r
 =\int_0^\iy r^{s+1}|f'|^2\df r
 -\f{s^2}{4}\int_0^\iy r^{s-1}|f|^2\df r .
\end{equation*}
Apply this estimate on each ray and \eqref{12.15.15} on each hemisphere.
From \eqref{12.15.16} we obtain
\begin{equation*}
 \begin{aligned}
 \int_{\R_+^N}|x|^\al|\nabla v|^2\df x
 &=\int_{\mb S_+^{N-1}}\int_0^\iy r^{s+1}|\pt_r v|^2\df r\df\omega
   +\int_0^\iy r^{s-1}\int_{\mb S_+^{N-1}}|\nabla_{\mb S}v|^2\df\omega\df r\\
 &\geq\left(\f{s^2}{4}+N-1\right)\int_{\R_+^N}|x|^{\al-2}|v|^2\df x .
 \end{aligned}
\end{equation*}
By \eqref{12.15.4} and density, this proves \eqref{12.15.14} on $V_a$.
\end{proof}

\Needspace{7\baselineskip}
The improved constant gives enough integrability to use a boundary
eigenfunction as a trial function at a different position.
\begin{lemma}\label{12.15.L5}
Under the hypotheses of Lemma~\ref{12.15.L4}, let $u\in V_a$ satisfy
\begin{equation}\label{12.15.17}
 q_a(u,\varphi)=\la\int_\Om u\varphi\df x,\quad \varphi\in V_a,
\end{equation}
where $\la>0$. Set
$\kappa=2\sqrt K=\sqrt{(N+\al-2)^2+4(N-1)}$.
Then for every $0\leq\de<\kappa$,
\begin{equation}\label{12.15.18}
 \int_\Om |x-a|^{\al-\de}|\nabla u|^2\df x<+\iy,\quad
 \int_\Om |x-a|^{\al-\de-2}|u|^2\df x<+\iy .
\end{equation}
In particular, $u\in H_0^1(\Om)$ and
\begin{equation}\label{12.15.19}
 \int_\Om |x-a|^{\al-1}|\nabla u|^2\df x<+\iy .
\end{equation}
\end{lemma}

\begin{proof}
	We prove this lemma by two steps. 
	
\textit{Step 1}. Weighted estimates.

Write $r=|x-a|$ and fix $0\leq\de<\kappa$. For $\e>0$, set
\begin{equation}\label{12.15.20}
 \theta_\e(x)=\min\left\{r^{-\f{\de}{2}},\e^{-\f{\de}{2}}\right\}.
\end{equation}
For fixed $\e$ this is a bounded Lipschitz function. Multiplication
by such a function is continuous in the form norm by the product
rule and boundedness of $w_a$. Products with $C_0^\iy(\Om)$ functions
belong to $H_0^1(\Om)\subset V_a$. By density,
$\theta_\e u,\theta_\e^2u\in V_a$.

Testing \eqref{12.15.17} with $\theta_\e^2u$ and expanding yields
\begin{equation}\label{12.15.21}
 \int_\Om r^\al|\nabla(\theta_\e u)|^2\df x
 =\la\int_\Om\theta_\e^2u^2\df x
 +\int_\Om r^\al u^2|\nabla\theta_\e|^2\df x.
\end{equation}
Let $I_\e=\int_\Om r^{\al-2}\theta_\e^2u^2\df x$.
Since $|\nabla\theta_\e|\leq\de\theta_\e(2r)^{-1}$ almost everywhere,
the last term is at most $(\f{1}{4}\de^2)I_\e$. Splitting the mass integral
at $r=R$ gives, for every $R>0$,
\begin{equation*}
 \int_\Om\theta_\e^2u^2\df x
 \leq R^{2-\al}I_\e+R^{-\de}\int_\Om u^2\df x .
\end{equation*}
By \eqref{12.15.14} and \eqref{12.15.21},
\begin{equation*}
 K I_\e\leq\int_\Om r^\al|\nabla(\theta_\e u)|^2\df x
 \leq\left(\f{\de^2}{4}+\la R^{2-\al}\right)I_\e
      +\la R^{-\de}\int_\Om u^2\df x .
\end{equation*}
As $\f{1}{4}\de^2<K$ and $\al<2$, we can choose $R>0$ so that
$\la R^{2-\al}=\f{1}{2}(K-\f{1}{4}\de^2)$. Absorbing the term containing
$I_\e$ and using the upper bound once more gives
\begin{equation}\label{12.15.22}
 \int_\Om r^{\al-2}\theta_\e^2u^2\df x
 +\int_\Om r^\al|\nabla(\theta_\e u)|^2\df x
 \leq C\int_\Om u^2\df x ,
\end{equation}
where $C$ depends only on $N,\al,\de$ and $\la$. The product rule gives
\begin{equation*}
 \int_\Om r^\al\theta_\e^2|\nabla u|^2\df x
 \leq2\int_\Om r^\al|\nabla(\theta_\e u)|^2\df x
    +\f{\de^2}{2}I_\e
 \leq C\int_\Om u^2\df x .
\end{equation*}
Since $\theta_\e^2\uparrow r^{-\de}$ as $\e\downarrow0$,
monotone convergence here and in the first term of \eqref{12.15.22}
proves \eqref{12.15.18}.

\textit{Step 2}. The unweighted Dirichlet condition.

Since $\kappa^2-4=(N+\al-2)^2+4(N-2)>0$, the exponents
$\de=1,\al,2$ are all admissible. Taking $\de=1$ yields
\eqref{12.15.19}, and taking $\de=\al$ gives
\begin{equation*}
 \int_\Om\left(|\nabla u|^2+r^{-2}u^2\right)\df x<+\iy .
\end{equation*}
Thus $u\in H^1(\Om)$. With the cutoffs of Lemma~\ref{12.15.L2},
$\zeta_\rho u\in H_0^1(\Om)$ and
\begin{equation*}
 \int_\Om|\nabla(u-\zeta_\rho u)|^2\df x
 \leq C\int_{\Om\cap B(a;2\rho)}
        \left(|\nabla u|^2+r^{-2}u^2\right)\df x\ra0 \text{ as }\rho\downarrow0 .
\end{equation*}
Here $|\nabla\zeta_\rho|\leq Cr^{-1}$ on its support. Since also
$\zeta_\rho u\ra u$ in $L^2(\Om)$, closedness gives $u\in H_0^1(\Om)$. We prove the lemma. 
\end{proof}

\Needspace{7\baselineskip}
On a convex domain, the weighted barycenter of the gradient energy
provides an explicit direction of strict decrease at each boundary point.
\begin{theorem}\label{12.15.T2}
Let $\Om\subset\R^N$ be a bounded convex domain, with $N\geq2$ and
$0<\al<2$. The map $a\mapsto\la_1(\Om;a)$ has no local minimizer on
$\pt\Om$ relative to $\ol\Om$. In particular, every global minimizer
lies in $\Om$.
\end{theorem}

\begin{proof}
Fix $a\in\pt\Om$ and let $u_a$ be the nonnegative normalized first
eigenfunction. A supporting hyperplane at $a$ places the open set
$\Om$ in an open half-space, so Lemma~\ref{12.15.L5} applies.
Taking $\de=2$ in \eqref{12.15.18}, we obtain
\begin{equation*}
 0<M_a:=\int_\Om |x-a|^{\al-2}|\nabla u_a|^2\df x<+\iy ,
\end{equation*}
where positivity follows from $q_a(u_a)=\la_1(\Om;a)>0$. Define
\begin{equation}\label{12.15.23}
 b_a=\f{1}{M_a}\int_\Om x|x-a|^{\al-2}|\nabla u_a|^2\df x .
\end{equation}
If $b_a\notin\Om$, separation of the open convex set $\Om$ from
$b_a$ gives a unit vector $\nu$ such that $(x-b_a)\cdot\nu<0$ for
all $x\in\Om$. Integrating against $|x-a|^{\al-2}|\nabla u_a|^2$
then gives a strictly negative number, whereas \eqref{12.15.23}
gives zero. Hence $b_a\in\Om$.

By convexity, $a_t=a+t(b_a-a)\in\Om$ for $0<t\leq1$.
Lemma~\ref{12.15.L5} gives $u_a\in H_0^1(\Om)\subset V_{a_t}$.
The Rayleigh principle therefore yields
\begin{equation}\label{12.15.24}
 \la_1(\Om;a_t)-\la_1(\Om;a)
 \leq q_{a_t}(u_a)-q_a(u_a)
 =\int_\Om\left(|x-a_t|^\al-|x-a|^\al\right)|\nabla u_a|^2\df x .
\end{equation}
The tangent line inequality for the concave function $s\mapsto s^{\f{1}{2}}$
at $s=|x-a|^2>0$ gives
\begin{equation*}
 |x-a_t|^\al-|x-a|^\al
 \leq\f{\al}{2}|x-a|^{\al-2}
 \bigl[-2t(x-a)\cdot(b_a-a)+t^2|b_a-a|^2\bigr].
\end{equation*}
Since $\int_\Om (x-a)|x-a|^{\al-2}|\nabla u_a|^2\df x=M_a(b_a-a)$,
substitution into \eqref{12.15.24} gives
\begin{equation}\label{12.15.25}
 \la_1(\Om;a_t)-\la_1(\Om;a)
 \leq-\f{\al}{2}M_a t(2-t)|b_a-a|^2<0,\quad 0<t\leq1 .
\end{equation}
As $a_t\ra a$ when $t\downarrow0$, this excludes a local minimum at $a$. We prove the theorem. 
\end{proof}

\begin{remark}\label{12.15.R5}
The comparison \eqref{12.15.25} uses one fixed eigenfunction along the
entire segment from $a$ to $b_a$. It requires neither a differentiable
boundary nor a position derivative of the eigenvalue at $a$.
\end{remark}

\section{Differentiability with respect to the interior degeneracy point}\label{S5}

\Needspace{7\baselineskip}
Translating the domain fixes the degeneracy point at the origin.
A second change of variables, equal to the identity near the origin,
then puts all nearby eigenvalue problems on a single energy space.
This construction gives smooth dependence on the position and, for
a smooth boundary, a flux balance at every interior critical point.

\begin{proposition}\label{12.15.P2}
Let $\Om\subset\R^N$ be a bounded connected domain, $N\geq2$ and
$0<\al<2$. For $a\in\Om$, let $u_a$ be the nonnegative first
eigenfunction with $\|u_a\|_{L^2(\Om)}=1$. Then
$a\mapsto\la_1(\Om;a)$ is of class $C^\iy$ in $\Om$.
If $\pt\Om$ is of class $C^2$, then
\begin{equation}\label{12.15.26}
 D_a\la_1(\Om;a)[h]=\int_{\pt\Om}|x-a|^\al
       (\pt_\nu u_a)^2(h\cdot\nu)\df S,\quad h\in\R^N ,
\end{equation}
where $\nu$ is the outward unit normal. In this case every interior
critical point $a$, in particular every interior local extremum, satisfies
\begin{equation}\label{12.15.27}
 \int_{\pt\Om}|x-a|^\al(\pt_\nu u_a)^2\nu\df S=0 .
\end{equation}
\end{proposition}

\begin{proof}
	We divide the proof of this proposition into three steps.
	
\textit{Step 1}. Reduction to a fixed space.

Fix $a\in\Om$ and write
\begin{equation*}
 D=\Om-a,\quad w(y)=|y|^\al,\quad
 v(y)=u_a(y+a),\quad \la=\la_1(\Om;a).
\end{equation*}
For small $p\in\R^N$, the translation $\xi=x-a-p$ converts the
problem at $a+p$ into one with weight $w(\xi)$ on $D_p=D-p$.
Choose $\chi\in C_0^\iy(D)$ with $0\leq\chi\leq1$ and $\chi=1$
near $0$. Extend $\chi$ by zero and set
\begin{equation*}
 \Psi_p(y)=y+\chi(y)p,\quad
 \Phi_p(y)=\Psi_p(y)-p=y-(1-\chi(y))p .
\end{equation*}
If $|p|\|\nabla\chi\|_\iy<1$, the map $y\mapsto\xi-\chi(y)p$ is a
contraction for each $\xi\in\R^N$. Hence $\Psi_p$ is bijective.
Since
\begin{equation*}
 D\Psi_p=D\Phi_p=I+p\otimes\nabla\chi,\quad
 J_p:=\det D\Phi_p=1+p\cdot\nabla\chi>0 ,
\end{equation*}
both maps are global diffeomorphisms. The map $\Psi_p$ fixes
$\R^N- D$ pointwise, so $\Psi_p(D)=D$ and $\Phi_p(D)=D_p$.
Moreover, $\Phi_p$ is the identity near $0$ and translates by $-p$
near $\pt D$.

Set $V(D)=H_0^1(D;w)$ and $B_p=(D\Phi_p)^{-T}$. For
$z=U\circ\Phi_p$ the chain rule gives
$(\nabla U)\circ\Phi_p=B_p\nabla z$. Changing variables
$\xi=\Phi_p(y)$ gives the mass and energy forms
\begin{align}
 m_p(z,\vp)&=\int_D z\vp J_p\df y,\label{12.15.28}\\
 q_p(z,\vp)&=\int_D w(\Phi_p(y))
            (B_p\nabla z)\cdot(B_p\nabla\vp)J_p\df y .
 \label{12.15.29}
\end{align}
In these coordinates $q_p$ denotes the pulled-back form. Define
\begin{equation*}
 A_p=J_p\,\f{w\circ\Phi_p}{w}\,B_p^TB_p ,
 \quad q_p(z,\vp)=\int_D w(A_p\nabla z)\cdot\nabla\vp\df y ,
\end{equation*}
taking the ratio to be one at $0$. On a fixed ball about $0$,
$A_p=I$ and $J_p=1$. On the remainder of $D$, $|y|$ and $|\Phi_p(y)|$
are uniformly bounded away from zero for small $p$. All derivatives
of $A_p$ and $J_p$ with respect to $p$ are therefore locally bounded
in $L^\iy(D)$. The forms depend smoothly on $p$ in the norm of
bounded bilinear forms on $V(D)$, and
\begin{equation*}
 \begin{aligned}
 |q_p(z,z)-q_0(z,z)|&\leq C|p|q_0(z,z),\\
 |m_p(z,z)-m_0(z,z)|&\leq C|p|m_0(z,z).
 \end{aligned}
\end{equation*}
These estimates first hold for smooth compactly supported functions.
By density, pullback by $\Phi_p$ extends to an isomorphism from
$H_0^1(D_p;w)$ onto $V(D)$, and the estimates hold for all $z\in V(D)$.

\textit{Step 2}. Smooth dependence of the first eigenvalue.

On a small neighborhood $U$ of $0$ in $\R^N$ define
\begin{equation*}
 \begin{aligned}
 \mc G\colon U\ts V(D)\ts\R&\ra [V(D)]'\ts\R,\\
 (p,z,\ell)&\mapsto
 \left(q_p(z,\cdot)-\ell m_p(z,\cdot),
            \f12\bigl(m_p(z,z)-1\bigr)\right).
 \end{aligned}
\end{equation*}
By Step~1, $\mc G$ is smooth and $\mc G(0,v,\la)=(0,0)$. Its
derivative $L=D_{(z,\ell)}\mc G(0,v,\la)$ is given by
\begin{equation*}
 L[\eta,\mu]=\left((q_0-\la m_0)(\eta,\cdot)-\mu m_0(v,\cdot),
                 m_0(v,\eta)\right).
\end{equation*}
By Lemma~\ref{12.15.L2} and Proposition~\ref{12.15.P1}, the second
eigenvalue $\la_2$ satisfies $\la_2>\la$. On the closed subspace
$V^\perp=\{\eta\in V(D)\colon m_0(v,\eta)=0\}$, the min-max
principle yields
\begin{equation*}
 q_0(\eta,\eta)-\la m_0(\eta,\eta)
 \geq\left(1-\f{\la}{\la_2}\right)q_0(\eta,\eta).
\end{equation*}
Thus $q_0-\la m_0$ is coercive on $V^\perp$ by \eqref{12.15.4}.

Given $(f,c)\in [V(D)]'\ts\R$, the equation $L[\eta,\mu]=(f,c)$
requires $\mu=-\langle f,v\rangle$ and $\eta=cv+\eta_0$ with
$\eta_0\in V^\perp$. By the Lax-Milgram theorem there is a unique
$\eta_0\in V^\perp$ satisfying
\begin{equation*}
 (q_0-\la m_0)(\eta_0,\vp)=\langle f,\vp\rangle, \mbox{ for all }\vp\in V^\perp.
\end{equation*}
Conversely these choices solve the first component against $v$ and
against every $\vp\in V^\perp$, hence against all of $V(D)$ by the
orthogonal decomposition. They also solve the second component.
Thus $L$ is bijective and has a bounded inverse.

The smooth implicit function theorem gives a local branch
$p\mapsto(v_p,\ell_p)$ with $\mc G(p,v_p,\ell_p)=(0,0)$ and
$(v_0,\ell_0)=(v,\la)$. By Step~1 and the min-max principle,
for $k=1,2$,
\begin{equation*}
 \f{1-C|p|}{1+C|p|}\la_k(\Om;a)
 \leq\la_k(\Om;a+p)
 \leq\f{1+C|p|}{1-C|p|}\la_k(\Om;a).
\end{equation*}
Since $\ell_p\to\la<\la_2$ and $\la_2(\Om;a+p)\to\la_2$, the
eigenvalue $\ell_p$ lies below $\la_2(\Om;a+p)$ for small $p$.
It must therefore equal $\la_1(\Om;a+p)$. This proves smoothness in
$\Om$ without any regularity assumption on $\pt\Om$.

\textit{Step 3}. The boundary formula.

Assume now that $\pt\Om$ is of class $C^2$. For $h\in\R^N$ let
$V(y)=-(1-\chi(y))h$, so that $\Phi_{th}(y)=y+tV(y)$. Primes on
the forms denote derivatives along $p=th$ at $t=0$ with the arguments
held fixed. Differentiate $q_{th}(v_{th},v)=\ell_{th}m_{th}(v_{th},v)$.
The terms containing $\dot v=\left.\f{\df}{\df t}v_{th}\right|_{t=0}$
cancel because $q_0(\dot v,v)=\la m_0(\dot v,v)$. As $m_0(v,v)=1$,
\begin{equation}\label{12.15.30}
 D_a\la_1(\Om;a)[h]=q'_0(v,v)-\la m'_0(v,v).
\end{equation}
We have $J'_0=\Div V$ and $B'_0=-(DV)^T$. Hence
\eqref{12.15.28}-\eqref{12.15.30} give
\begin{equation}\label{12.15.31}
 \begin{aligned}
 &D_a\la_1(\Om;a)[h]\\
 &=\int_D(\nabla w\cdot V+w\Div V)|\nabla v|^2\df y-2\int_D w(DV\nabla v)\cdot\nabla v\df y
       -\la\int_D v^2\Div V\df y .
 \end{aligned}
\end{equation}

Choose $\rho>0$ with $\ol{B(0;2\rho)}\subset D$ and $V=0$ in
$B(0;2\rho)$. Away from $0$, the equation is uniformly elliptic
on every closed subregion of $\ol D$ separated from $0$. The trace
of $v$ on $\pt D$ vanishes by approximation in $V(D)$ and uniform
positivity of the weight in a boundary collar. Interior and boundary
regularity thus give $v\in H^2(D-\ol{B(0;\rho)})$.
On this punctured domain define
\begin{equation*}
 \mc F=(w|\nabla v|^2-\la v^2)V-2w(V\cdot\nabla v)\nabla v .
\end{equation*}
Then $\mc F\in W^{1,1}$ and $-\Div(w\nabla v)=\la v$ gives
\begin{equation*}
 \Div\mc F=(\nabla w\cdot V+w\Div V)|\nabla v|^2
          -2w(DV\nabla v)\cdot\nabla v-\la v^2\Div V .
\end{equation*}
The field vanishes near the inner sphere. On $\pt D$,
$\nabla v=(\pt_\nu v)\nu$ in the trace sense. Consequently,
$\mc F\cdot\nu=-w(\pt_\nu v)^2 V\cdot\nu$ there. The divergence
theorem, \eqref{12.15.31} and $V=-h$ near $\pt D$ imply
\begin{equation*}
 D_a\la_1(\Om;a)[h]
 =\int_{\pt D}\mc F\cdot\nu\df S
 =\int_{\pt D}|y|^\al(\pt_\nu v)^2(h\cdot\nu)\df S .
\end{equation*}
Translation gives \eqref{12.15.26}. At a critical point the derivative
vanishes for every $h$, proving \eqref{12.15.27}. We prove the proposition. 
\end{proof}

\Needspace{7\baselineskip}
The following estimate makes the singular coefficient in the volume
formula integrable and controls the regularization error uniformly on
compact subsets of $\Om$.

\begin{lemma}\label{12.16.L1}
Let $\Om\subset\R^N$ be a bounded domain, $N\geq2$, $0<\al<2$ and
$a\in\Om$. Suppose that $u\in V_a$ satisfies
\begin{equation*}
 q_a(u,\vp)=\la\int_\Om u\vp\df x
 \quad\text{for all }\vp\in V_a
\end{equation*}
for some $\la>0$. Then
\begin{equation}\label{12.16.1}
 u\in H_0^1(\Om),\quad
 \int_\Om |x-a|^{\al-2}|\nabla u|^2\df x<+\iy .
\end{equation}
For any compact $E\subset\Om$ and $\Lambda>0$, the integral in
\eqref{12.16.1} is at most $C_{E,\Lambda}\|u\|_{L^2(\Om)}^2$
whenever $a\in E$ and $0<\la\leq\Lambda$.
\end{lemma}

\begin{proof}
Translate $a$ to the origin, write $r=|x|$, $B_R=B(0;R)$ and set
\begin{equation*}
 K_0=\f{(N+\al-2)^2}{4},\quad K=K_0+N-1>1 .
\end{equation*}
For $u\ne0$, we normalize
$\|u\|_{L^2(\Om)}=1$ and fix $\Lambda\geq\la$. 

We divide the proof of this lemma into four steps.

\textit{Step 1}. A weighted bound for $u$.

We claim that
\begin{equation}\label{12.16.2}
 \int_\Om r^{-\al}u^2\df x\leq C .
\end{equation}
For $\al\leq1$, this follows from \eqref{12.15.4} since
$r^{-\al}=r^{2-2\al}r^{\al-2}$ and $q_a(u)=\la$.
For $\al>1$, set $\de=2\al-2$ and
$\theta_\e=\max\{r,\e\}^{-\f{\de}{2}}$. With
$I_\e=\int_\Om r^{\al-2}\theta_\e^2 u^2\df x$, the multiplier
argument of Lemma~\ref{12.15.L5} now uses the ordinary weighted
Hardy inequality \eqref{12.15.4}. Indeed, $\theta_\e$ is a bounded
Lipschitz multiplier for fixed $\e>0$. Testing with $\theta_\e^2u$,
using $|\nabla\theta_\e|\leq\de\theta_\e(2r)^{-1}$ and splitting the mass
integral at $r=s$ give
\begin{equation*}
 \begin{aligned}
 K_0I_\e
 &\leq\int_\Om r^\al|\nabla(\theta_\e u)|^2\df x =\la\int_\Om\theta_\e^2u^2\df x
   +\int_\Om r^\al u^2|\nabla\theta_\e|^2\df x \leq\left(\Lambda s^{2-\al}+\f{\de^2}{4}\right)I_\e
       +\Lambda s^{-\de}.
 \end{aligned}
\end{equation*}
Since $\al<N$, we have $\de<N+\al-2=2\sqrt{K_0}$. Choose $s>0$
so that the coefficient of $I_\e$ on the right is less than $K_0$.
This bounds $I_\e$ independently of $\e$. As $\al-2-\de=-\al$,
monotone convergence proves \eqref{12.16.2}.

\textit{Step 2}. The spherical mean.

Choose $R>0$ such that $\ol{B_R}\subset\Om$ and
$1+\Lambda R^{2-\al}<K$. Write $S=\mb S^{N-1}$ and define
\begin{equation*}
 m(r)=\f{1}{|S|}\int_S u(r\omega)\df\omega,\quad
 M(x)=m(|x|),\quad z(x)=u(x)-M(x)\mbox{ for  }0<|x|<R.
\end{equation*}
Jensen's inequality and \eqref{12.16.2} imply
\begin{equation}\label{12.16.3}
 \int_0^R r^{N-1-\al}m^2(r)\df r
 \leq\f{1}{|S|}\int_{B_R}r^{-\al}u^2\df x\leq C.
\end{equation}
The eigenfunction is smooth off the origin. Averaging its equation
over $S$ and using $\int_S\De_S u(r\omega)\df\omega=0$ give
\begin{equation*}
 -\bigl(r^{N+\al-1}m'(r)\bigr)'=\la r^{N-1}m(r),\quad 0<r<R .
\end{equation*}
The flux $F(r)=r^{N+\al-1}m'(r)$ has a finite limit at zero because
$r^{N-1}m\in L^1(0,R)$. Moreover, Jensen's inequality gives
\begin{equation*}
 \int_0^R r^{1-N-\al}|F|^2\df r
 =\int_0^R r^{N+\al-1}|m'|^2\df r
 \leq\f1{|S|}\int_{B_R}r^\al|\nabla u|^2\df x<+\iy.
\end{equation*}
Since $r^{1-N-\al}$ is not integrable at zero, $F(0+)=0$. Thus
\begin{equation*}
 m'(r)=-\la r^{1-N-\al}\int_0^r s^{N-1}m(s)\df s .
\end{equation*}
The Cauchy-Schwarz inequality, Tonelli's theorem and
\eqref{12.16.3} yield
\begin{equation*}
 \begin{aligned}
 \int_0^R r^{N+\al-3}|m'|^2\df r
 &\leq\f{\la^2}{N}\int_0^R r^{-1-\al}
      \int_0^r s^{N-1}m^2(s)\df s\df r\\
 &=\f{\la^2}{N}\int_0^R s^{N-1}m^2(s)
      \int_s^R r^{-1-\al}\df r\df s \leq\f{\la^2}{N\al}\int_0^R s^{N-1-\al}m^2(s)\df s\leq C .
 \end{aligned}
\end{equation*}
Consequently,
\begin{equation}\label{12.16.4}
 \int_{B_R}r^{\al-2}|\nabla M|^2\df x
 =|S|\int_0^R r^{N+\al-3}|m'|^2\df r\leq C .
\end{equation}

\textit{Step 3}. The component with zero spherical mean.

Let $P$ denote spherical averaging on $B_R$, so $Pu=M$ and $Pz=0$.
For smooth $f$, $Pf$ is the average of its rotations. Thus $P$
preserves smoothness and maps $C_0^\iy(B_R)$ into itself.
Jensen's inequality yields
\begin{equation*}
 \|Pf\|_{L^2(B_R)}\leq\|f\|_{L^2(B_R)},\quad
 \int_{B_R}r^\al|\nabla Pf|^2\df x
 \leq\int_{B_R}r^\al|\nabla f|^2\df x .
\end{equation*}
For $\psi\in C_0^\iy(B_R)$ with $P\psi=0$, the Poincar\'e inequality
on $S$ gives $\int_S|\nabla_S\psi|^2\df\omega
\geq(N-1)\int_S\psi^2\df\omega$ at each radius. The radial Hardy
inequality in Lemma~\ref{12.15.L4} also applies along each ray here,
since the boundary term at zero is $O(r^{N+\al-2})$. Adding the
radial and angular estimates yields
\begin{equation}\label{12.16.5}
 K\int_{B_R}r^{\al-2}\psi^2\df x
 \leq\int_{B_R}r^\al|\nabla\psi|^2\df x .
\end{equation}
This extends to all $\psi\in H_0^1(B_R;r^\al)$ with $P\psi=0$.
Indeed, for smooth compactly supported approximants $\psi_j$,
$(I-P)\psi_j$ still converges to $\psi$ in the form norm, so the
claim follows by Fatou's lemma.

Choose a radial cutoff $\eta\in C_0^\iy(B_R)$ with $0\leq\eta\leq1$,
$\eta=1$ on $B_{\f{R}{2}}$ and $|\nabla\eta|\leq CR^{-1}$. Set
$g_\e(x)=\eta(x)(r^2+\e^2)^{-\f{1}{2}}$. If $u_j\in C_0^\iy(\Om)$
converges to $u$ in $V_a$, then for fixed $\e>0$ and $i=1,2$,
$g_\e^i(I-P)(u_j|_{B_R})$ converges to $g_\e^iz$ in the form norm
on $B_R$. Hence $g_\e z$ and $g_\e^2z$ extend by zero to elements
of $V_a$. For $\vp=g_\e^2z$, the identity $P\vp=0$ gives
\begin{equation*}
 \int_{B_R}M\vp\df x=0,\quad
 \int_{B_R}r^\al\nabla M\cdot\nabla\vp\df x
 =\int_0^R r^{N+\al-1}m'(r)
       \int_S\pt_r\vp(r\omega)\df\omega\df r=0 .
\end{equation*}
Testing the eigenvalue equation with $\vp$ gives
\begin{equation*}
 A_\e:=\int_{B_R}r^\al|\nabla(g_\e z)|^2\df x
 =\la\int_{B_R}g_\e^2z^2\df x
  +\int_{B_R}r^\al z^2|\nabla g_\e|^2\df x .
\end{equation*}
On $B_{\f{R}{2}}-\{0\}$ we have $|\nabla g_\e|\leq g_\e r^{-1}$.
On $B_R- B_{\f{R}{2}}$, $|\nabla g_\e|\leq CR^{-2}$. Setting
$J_\e=\int_{B_R}r^{\al-2}g_\e^2z^2\df x$ and applying
\eqref{12.16.5} to $g_\e z$, we obtain
\begin{equation*}
 KJ_\e\leq A_\e\leq(1+\Lambda R^{2-\al})J_\e
       +C_R\|z\|_{L^2(B_R)}^2.
\end{equation*}
Here $\|z\|_{L^2(B_R)}\leq1$ by orthogonality. The choice of $R$
bounds both $J_\e$ and $A_\e$ independently of $\e$. Since
\begin{equation*}
 \int_{B_{R/2}}\f{r^\al}{r^2+\e^2}|\nabla z|^2\df x
 \leq2A_\e+2J_\e\leq C ,
\end{equation*}
monotone convergence yields
\begin{equation}\label{12.16.6}
 \int_{B_\f{R}{2}}r^{\al-2}|\nabla z|^2\df x\leq C .
\end{equation}

\textit{Step 4}. Uniformity and the Dirichlet condition.

Combining \eqref{12.16.4} and \eqref{12.16.6} controls the weighted
integral in \eqref{12.16.1} on $B_{\f{R}{2}}$. Outside that ball the
contribution is at most $4R^{-2}q_a(u)\leq4R^{-2}\Lambda$.
Before translation, for $a\in E$ we can choose the same $R$ smaller
than $\dist(E,\pt\Om)$, and the choice of $s$ in Step~1 is also
uniform. Rescaling $u$ proves the stated bound.

Because $r^{-\al}$ is locally integrable, convergence in $V_a$
implies local $L^1$ convergence of gradients by Cauchy-Schwarz.
The gradient just estimated is therefore the distributional gradient
across $0$. Since $r^{\al-2}\geq(\diam\Om)^{\al-2}$, we have
$u\in H^1(\Om)$. Finally $\eta u\in H_0^1(\Om)$ by compact support,
while $(1-\eta)u_j\to(1-\eta)u$ in $H^1(\Om)$ because the weight
is bounded away from zero on the support of $1-\eta$.
Thus $u\in H_0^1(\Om)$.
\end{proof}

\Needspace{7\baselineskip}
The volume formula identifies every interior critical position with
the barycenter in \eqref{12.15.23}, even for a nonsmooth domain.

\begin{corollary}\label{12.16.C1}
Let $\Om\subset\R^N$ be bounded and connected, $N\geq2$ and
$0<\al<2$. With $u_a$ as in Proposition~\ref{12.15.P2},
\begin{equation}\label{12.15.32}
 D_a\la_1(\Om;a)[h]
 =-\al\int_\Om |x-a|^{\al-2}\bigl((x-a)\cdot h\bigr)
                         |\nabla u_a|^2\df x ,
 \quad a\in\Om,\quad h\in\R^N.
\end{equation}
In particular, defining $M_a$ and $b_a$ as in the proof of
Theorem~\ref{12.15.T2}, we have
$\nabla_a\la_1(\Om;a)=\al M_a(a-b_a)$.
\end{corollary}

\begin{proof}
By Lemma~\ref{12.16.L1}, $u_a\in H_0^1(\Om)$ and
$M_a:=\int_\Om |x-a|^{\al-2}|\nabla u_a|^2\df x<+\iy$.
Fix $h\in\R^N$. For small $t>0$, $a+th\in\Om$ and
$u_a\in H_0^1(\Om)\subset V_{a+th}$. Testing at $a+th$ with $u_a$
and using concavity of $s\mapsto s^{\f{1}{2}}$ at $s=|x-a|^2$ for
$x\neq a$, we obtain
\begin{equation*}
 \begin{aligned}
 \la_1(\Om;a+th)-\la_1(\Om;a)
 &\leq\int_\Om (|x-a-th|^\al-|x-a|^\al)|\nabla u_a|^2\df x\\
 &\leq-\al t\int_\Om |x-a|^{\al-2}\bigl((x-a)\cdot h\bigr)
               |\nabla u_a|^2\df x+\f{\al}{2}t^2|h|^2M_a .
 \end{aligned}
\end{equation*}
Divide by $t$ and let $t\downarrow0$. Proposition~\ref{12.15.P2}
gives the upper bound in \eqref{12.15.32}. Using $-h$ in place of
$h$ gives the reverse bound by linearity of the derivative. The
barycenter identity follows from \eqref{12.15.23} and $M_a>0$.
\end{proof}

\section{The unique minimizing position in a ball}\label{S6}

\Needspace{7\baselineskip}
Write $B_R(c)=B(c;R)$ and let $V_a(D)$ denote the energy space
of Section~\ref{S2} with $\Om$ replaced by $D$.
The equality case of a sharp volume bound identifies the center
of a ball as its unique minimizing position.

\begin{theorem}\label{12.16.T1}
Let $N\geq2$ and $0<\al<2$. Write $\omega_N=|B_1(0)|$ and let
$j_{\nu,1}$ be the first positive zero of the Bessel function
$J_\nu$ of the first kind. Set
\begin{equation}\label{12.16.7}
 \kappa=\f{2-\al}{2},\quad
 \beta=\f{N+\al-2}{2},\quad
 \nu=\f{\beta}{\kappa},\quad
 C_{N,\al}=\kappa^2j_{\nu,1}^{\,2}.
\end{equation}
For every $R>0$, $c\in\R^N$ and $a\in\ol{B_R(c)}$,
\begin{equation}\label{12.16.8}
 \la_1(B_R(c);a)\geq\la_1(B_R(c);c)
 =C_{N,\al}R^{\al-2},
\end{equation}
with equality if and only if $a=c$.
More generally, for every bounded Lipschitz domain $D\subset\R^N$
and every $a\in\ol D$,
\begin{equation}\label{12.16.9}
 \la_1(D;a)\geq C_{N,\al}
 \left(\f{\omega_N}{|D|}\right)^{\f{2-\al}{N}} .
\end{equation}
Equality holds if and only if $D=B_{R_D}(a)$, where
$R_D=(\f{|D|}{\omega_N})^\f{1}{N}$.
\end{theorem}

\begin{proof}
	We prove this theorem in three steps.
	
\textit{Step 1}. Comparison with a ball.

Write $B_s=B_s(0)$ and set $R=R_D$. Let $f^*$ denote the
Schwarz symmetric decreasing rearrangement of $|f|$ with respect
to Lebesgue measure, and put
\begin{equation*}
 \mc E(f)=\int_{\R^N}|y|^\al|\nabla f(y)|^2\df y.
\end{equation*}
For $f\in C_0^\iy(\R^N)$, the weighted P\'olya-Szeg\H{o}
inequality and equimeasurability give
\begin{equation}\label{12.16.10}
 \mc E(f^*)\leq\mc E(f),\quad
 \|f^*\|_{L^2(\R^N)}=\|f\|_{L^2(\R^N)} .
\end{equation}
For the first inequality we use \cite[Corollary~8.1]{AlvinoEtAl2017}
with $p=2$ and weight parameter $\f{\al}{2}$.

Let $u$ be a nonnegative $L^2(D)$-normalized first eigenfunction
at $a$, given by Proposition~\ref{12.15.P1}. Extend $v(y)=u(a+y)$
by zero outside $D-a$. Take $u_n\in C_0^\iy(D)$ converging to $u$
in $V_a(D)$ and denote their translated zero extensions by $v_n$.
Then $v_n\to v$ in $L^2(\R^N)$ and
$\mc E(v_n)\to\mc E(v)=\la_1(D;a)$. To justify the weak gradients
of these zero extensions, take a ball $B_L$ containing both
$\ol{D-a}$ and $\ol{B_R}$. For $\phi\in C_0^\iy(B_L)$,
\begin{equation*}
 \|\nabla\phi\|_{L^1(B_L)}
 \leq\left(\int_{B_L}|y|^{-\al}\df y\right)^\f{1}{2}
       \mc E(\phi)^\f{1}{2}.
\end{equation*}
Since $\al<N$, convergence in the form norm on either domain implies
convergence of the zero extensions in $W^{1,1}(\R^N)$.

The ordinary P\'olya-Szeg\H{o} inequality gives $v_n^*\in H^1(\R^N)$.
Since $|\supp v_n|<|B_R|$, each $v_n^*$ has compact support in $B_R$,
so $v_n^*\in H_0^1(B_R)\subset V_0(B_R)$. By \eqref{12.16.10}
the sequence is bounded in $V_0(B_R)$. Rearrangement is a contraction
in $L^2$, so $v_n^*\to v^*$ in $L^2(\R^N)$. Thus $v^*\in V_0(B_R)$
and $v_n^*\ra v^*$ weakly in $V_0(B_R)$, since every weakly
convergent subsequence has this same limit. In particular,
$v^*\in W^{1,1}(\R^N)$ by the estimate above. Weak lower
semicontinuity and $\|v^*\|_{L^2(B_R)}=1$ give
\begin{equation*}
 \la_1(B_R;0)\leq\mc E(v^*)
 \leq\liminf_{n\to\iy}\mc E(v_n^*)\leq\mc E(v)=\la_1(D;a).
\end{equation*}

For the equality argument, put $k=\f{\al}{2}\in(0,1)$. For a bounded
set $E$ of finite perimeter and positive measure, let $\pt^*E$ be
its reduced boundary and $E^*$ the ball centered at the origin
with $|E^*|=|E|$. The weighted isoperimetric inequality gives
\begin{equation}\label{12.16.11}
 P_k(E):=\int_{\pt^*E}|y|^k\df\mc H^{N-1}
 \geq N\omega_N^{\f{1-k}{N}}|E|^{\f{N-1+k}{N}}=P_k(E^*).
\end{equation}
For $0<k<1$, equality holds precisely when $E=E^*$ up to a null set.
For $N\geq3$ this is \cite[Theorem~5.3 and Remark~5.2]{AlvinoEtAl2017}
with volume exponent zero. For $N=2$ see
\cite[Corollary~5.2]{AlvinoEtAl2017} and
\cite[Theorem~1.1]{McGillivray} with volume and perimeter exponents
$(0,k)$. The point $0$ contributes no perimeter in this dimension.

\textit{Step 2}. The eigenvalue at the center.

By rotational invariance and simplicity, the positive normalized
first eigenfunction on $B_R$ with degeneracy point $0$ is radial.
Write it as $U(r)$, where $r=|y|$, and put $\la=\la_1(B_R;0)$.
Then
\begin{equation}\label{12.16.12}
 -\bigl(r^{N-1+\al}U'(r)\bigr)'=\la r^{N-1}U(r)
 \mbox{ for }0<r<R,\quad U(R)=0 .
\end{equation}
The substitutions $s=\sqrt{\la}\,r^\kappa\kappa^{-1}$ and
$U(r)=r^{-\beta}F(s)$ reduce \eqref{12.16.12} to Bessel's equation
\begin{equation*}
 s^2 F''(s)+sF'(s)+(s^2-\nu^2)F(s)=0 .
\end{equation*}
Hence $F=A J_\nu+B Y_\nu$, where $Y_\nu$ is the Bessel function
of the second kind. As $\nu>0$, we have
\begin{equation*}
 J_\nu(s)\sim\f{(\f{s}{2})^\nu}{\Gamma(\nu+1)},\quad
 Y_\nu(s)\sim-\f{\Gamma(\nu)}{\pi}\left(\f{s}{2}\right)^{-\nu} \text{ as }s\downarrow0 .
\end{equation*}
If $B\neq0$, then $\kappa\nu=\beta$ gives
$U(r)\sim C_0r^{-2\beta}$ near zero with $C_0\neq0$.
Since $N+\al-3-4\beta=-1-2\beta<-1$, this would imply
$\int_0^R r^{N+\al-3}U(r)^2\df r=\iy$, contradicting
\eqref{12.15.4}. Thus $B=0$ and $U(0):=\lim_{r\downarrow0}U(r)>0$.
Positivity on $(0,R)$ and $U(R)=0$ select the first positive zero
of $J_\nu$. Consequently,
\begin{equation}\label{12.16.13}
 \la_1(B_R;0)=\kappa^2j_{\nu,1}^{\,2}R^{\al-2},\quad
 U(r)=Cr^{-\beta}J_\nu\!\left(j_{\nu,1}(rR^{-1})^\kappa\right),
\end{equation}
where $C>0$ is fixed by normalization. Since $R=R_D$, Step~1
now proves \eqref{12.16.9}.

By \eqref{12.16.12} and the boundedness of $U$ near zero,
$r^{N-1+\al}U'(r)$ has a finite limit at zero. A nonzero limit
would contradict finite weighted energy, since
$\int_0^R r^{1-N-\al}\df r=\iy$. Hence
\begin{equation*}
 U'(r)=-\la r^{1-N-\al}\int_0^r s^{N-1}U(s)\df s<0
 \mbox{ for }0<r\leq R.
\end{equation*}
In particular, $r^k|U'(r)|\leq(\f{\la U(0)}{N})r^{1-k}$.

\textit{Step 3}. Characterization of equality.

If equality holds in \eqref{12.16.9}, all the inequalities in the
Rayleigh quotient comparison of Step~1 are equalities. Thus
$\mc E(v)=\mc E(v^*)$ and $v^*(y)=U(|y|)$ on $B_R$, with $v^*=0$
outside $B_R$. Write $T=U(0)$ and define
\begin{equation*}
 \rho(t)=U^{-1}(t),\quad G(t)=\rho(t)^k|U'(\rho(t))|
 \mbox{ for }0<t<T.
\end{equation*}
Set $G=0$ outside $(0,T)$. Step~2 gives $G>0$ on $(0,T)$,
$\sup G<\iy$, and $G(0+)=R^k|U'(R)|>0$.
The separate value $G(0)=0$ accounts for the zero extension.
Since $\rho(U(r))=r$ for $0<r<R$ and $G(0)=0$, we have
$G(v^*)=|y|^k|\nabla v^*|$ almost everywhere in $\R^N$.
Equimeasurability gives
\begin{equation*}
 \int_{\R^N}G(v)^2\df y=\int_{\R^N}G(v^*)^2\df y=\mc E(v^*).
\end{equation*}
For $0<t<T$, put $E_t=\{v>t\}$. Then
$E_t^*=\{v^*>t\}=B_{\rho(t)}$ up to null sets.
For $f=v,v^*$ the Sobolev coarea formula yields
\begin{equation*}
 \int_{\R^N}G(f)|y|^k|\nabla f|\df y
 =\int_0^T G(t)P_k(\{f>t\})\df t .
\end{equation*}
For $f=v^*$ this quantity equals $\mc E(v^*)$. Expanding the
square and using $2k=\al$ gives
\begin{equation*}
 \begin{aligned}
 0=\mc E(v)-\mc E(v^*)
 &=\int_{\R^N}\bigl(|y|^k|\nabla v|-G(v)\bigr)^2\df y +2\int_0^T G(t)\bigl[P_k(E_t)-P_k(E_t^*)\bigr]\df t .
 \end{aligned}
\end{equation*}
Both terms are nonnegative by \eqref{12.16.11}. As $G(t)>0$ for
$0<t<T$, the second term can vanish only if $P_k(E_t)=P_k(E_t^*)$
for almost every $t\in(0,T)$. By the equality case in \eqref{12.16.11},
$E_t=B_{\rho(t)}$ up to a null set at each such level.

Choose a sequence of these levels $t_j\downarrow0$. Then
$\rho(t_j)\uparrow R$. Since $u>0$ almost everywhere in $D$ by
Proposition~\ref{12.15.P1}, taking countable unions gives
\begin{equation*}
 D-a=\{v>0\}=\bigcup_j E_{t_j}
     =\bigcup_j B_{\rho(t_j)}=B_R
 \quad\text{up to null sets}.
\end{equation*}
Two open sets agreeing almost everywhere have the same closure,
since every ball about a point of either set meets the other.
Both $D-a$ and $B_R$ are the interiors of their closures by the
Lipschitz boundary assumption. Hence $D=B_R(a)$.
The converse follows from \eqref{12.16.13} by translation.
Taking $D=B_R(c)$ proves \eqref{12.16.8} with equality exactly at $a=c$.
\end{proof}

\begin{remark}\label{12.16.R1}
Rotational invariance about $c$ and Theorem~\ref{12.15.T1} give
a continuous function $\Lambda\colon[0,R]\to\R$ such that
\begin{equation*}
 \la_1(B_R(c);a)=\Lambda(|a-c|),\quad a\in\ol{B_R(c)}.
\end{equation*}
Theorem~\ref{12.16.T1} yields $\Lambda(0)<\Lambda(s)$ for $0<s\leq R$.
The rearrangement argument leaves both the monotonicity of $\Lambda$
on $[0,R]$ and the location of its maximum undecided.
\end{remark}

\Needspace{10\baselineskip}
\section{Interior maximizers on a smooth nonconvex domain}\label{S7}

\Needspace{7\baselineskip}
A small central ball joined to $2N$ larger balls by thin tubes
provides a domain on which every maximizing position is interior.

\begin{theorem}\label{12.17.T1}
Let $N\geq2$ and $0<\al<2$. There exists a bounded, connected,
nonconvex domain $\Om\subset\R^N$ with $C^\iy$ boundary and
$0\in\Om$ such that
\begin{equation}\label{12.16.14}
 \la_1(\Om;0)>\max_{a\in\pt\Om}\la_1(\Om;a).
\end{equation}
Consequently, every global maximizer of $a\mapsto\la_1(\Om;a)$
on $\ol\Om$ lies in $\Om$.
\end{theorem}

\begin{proof}
	We prove this theorem in five steps. 
	
\textit{Step 1}. Comparison for points outside a ball.

For a bounded domain $U$ and any $b\in\R^N$, set
\begin{equation*}
 \la_1(U;b)=\inf_{0\neq v\in C_0^\iy(U)}
 \f{\int_U|x-b|^\al|\nabla v|^2\df x}{\int_U v^2\df x}.
\end{equation*}
For $b\in\ol U$ this agrees with \eqref{12.15.2} by density.
For $b\notin\ol U$ the weight is bounded above and below by
positive constants on $U$, so $V_b(U)=H_0^1(U)$. Extension by zero
gives $\la_1(U_2;b)\leq\la_1(U_1;b)$ whenever $U_1\subset U_2$.

Fix $r>0$ and $R>4r$. Let $e_1,\ldots,e_N$ denote the coordinate
unit vectors and put $F(s)=\la_1(B_r(0);se_1)$ for $s\geq0$.
Translation and rotation give
\begin{equation}\label{12.16.15}
 \la_1(B_r(c);a)=F(|a-c|),\quad a,c\in\R^N.
\end{equation}
For $r<s_1<s_2$ and $x\in B_r(0)$,
\begin{equation*}
 |x-s_2e_1|^2-|x-s_1e_1|^2=(s_2-s_1)(s_2+s_1-2x_1)>0 .
\end{equation*}
Let $u_{s_2}$ be an $L^2$-normalized first eigenfunction for $F(s_2)$.
Since $\nabla u_{s_2}\not\equiv0$, testing at $s_1$ gives
\begin{equation*}
 \begin{aligned}
 F(s_1)&\leq\int_{B_r(0)}|x-s_1e_1|^\al|\nabla u_{s_2}|^2\df x<\int_{B_r(0)}|x-s_2e_1|^\al|\nabla u_{s_2}|^2\df x=F(s_2).
 \end{aligned}
\end{equation*}
Thus $F$ is strictly increasing on $(r,\iy)$.

\textit{Step 2}. Construction of the domains.

Choose $\{c_1,\ldots,c_{2N}\}=\{\pm Re_i\colon 1\leq i\leq N\}$.
By Theorem~\ref{12.16.T1},
$\la_1(B_h(0);0)=C_{N,\al}h^{\al-2}\to+\iy$ as $h\downarrow0$.
We may therefore fix $h$ such that
\begin{equation}\label{12.16.16}
 0<h<\min\left\{r,\f{R}{4\sqrt N}\right\},
 \quad\la_1(B_h(0);0)>F(R).
\end{equation}
Let $U_0=B_h(0)$ and $U_j=B_r(c_j)$ for $1\leq j\leq2N$.
These balls have pairwise disjoint closures. Set
\begin{equation*}
 G=\bigcup_{j=0}^{2N}U_j,\quad
 K=\ol G\cup\bigcup_{j=1}^{2N}[0,c_j].
\end{equation*}
The set $K$ is compact and connected. Since $N\geq2$, the spheres
and line segments covering $K- G$ have zero Lebesgue measure.

For each $0<\e<r$, choose a connected open set $\Om_\e$ with
$C^\iy$ boundary such that
\begin{equation}\label{12.16.17}
 K\subset\Om_\e\subset K_\e
 :=\{x\in\R^N\colon \dist(x,K)<\e\}.
\end{equation}
Indeed, let $d_\e$ be the convolution of $d=\dist(\cdot,K)$ with
a standard mollifier of radius $\f{\e}{10}$. Since $d$ is $1$-Lipschitz,
$\|d_\e-d\|_\iy\leq\f{\e}{10}$. By Sard's theorem we can choose a regular
value $\tau\in(\f{\e}{5},\f{3\e}{10})$ of $d_\e$. Then
$K\subset\{d_\e<\tau\}\subset K_\e$, and the component containing
$K$ has the required smooth boundary. All these domains lie in
$D=B_{2R}(0)$, since $R+r+\e<2R$.

\textit{Step 3}. The eigenvalue at the origin as the tubes shrink.

We claim that
\begin{equation}\label{12.16.18}
 \lim_{\e\downarrow0}\la_1(\Om_\e;0)=F(R).
\end{equation}
Since $U_1\subset\Om_\e$, Step~1 gives
\begin{equation}\label{12.16.19}
 \la_1(\Om_\e;0)\leq\la_1(U_1;0)=F(R).
\end{equation}
We use the compact embedding $V_0(D)\hra L^2(D)$ from
Lemma~\ref{12.15.L2} and the Hardy inequality \eqref{12.15.4} on $D$,
\begin{equation}\label{12.16.20}
 \int_D |x|^{\al-2}v^2\df x
 \leq\f{4}{(N+\al-2)^2}\int_D|x|^\al|\nabla v|^2\df x,
 \quad v\in V_0(D).
\end{equation}

Choose $\e_n\downarrow0$ along which $\la_1(\Om_{\e_n};0)$ converges
to its lower limit as $\e\downarrow0$. Let $u_n$ be an $L^2$-normalized
first eigenfunction at $0$ on $\Om_{\e_n}$, extended by zero to $D$.
By density the extension preserves the form norm. Thus $u_n\in V_0(D)$
and
\begin{equation*}
 \|u_n\|_{L^2(D)}=1,\quad
 \int_D |x|^\al|\nabla u_n|^2\df x
 =\la_1(\Om_{\e_n};0)\leq F(R).
\end{equation*}
After passing to a subsequence, 
\begin{equation*}
 u_n\ra u\ \text{weakly in }V_0(D),\quad
 u_n\to u\ \text{in }L^2(D),\quad \|u\|_{L^2(D)}=1 .
\end{equation*}
For each $m\geq1$, \eqref{12.16.17} implies that $u_n$ vanishes
almost everywhere on $\{x\in D\colon \dist(x,K)\geq\f{1}{m}\}$ for all large $n$.
By strong $L^2$ convergence $u$ vanishes almost everywhere on each
such set, hence on $D- K$. Since $|K- G|=0$,
$u=0$ almost everywhere on $D- G$.

We verify the Dirichlet condition separately on each ball.
Choose $\chi_j\in C_0^\iy(D)$, $0\leq j\leq2N$, with pairwise
disjoint supports and $\chi_j=1$ near $\ol{U_j}$. Put $w_j=\chi_j u$.
Then $w_j\in V_0(D)$ by the product rule and density, $w_j=0$
almost everywhere outside $U_j$, and $u=\sum_{j=0}^{2N}w_j$.
For $j\geq1$, the weight is uniformly positive on $\supp\chi_j$,
so $w_j\in H_0^1(D)$. The traces from the two sides of $\pt U_j$
agree, and the exterior trace is zero. Hence
\begin{equation}\label{12.16.21}
 w_j|_{U_j}\in H_0^1(U_j)=V_0(U_j),\quad 1\leq j\leq2N.
\end{equation}
For $0<2\rho<h$, take a smooth cutoff $0\leq\eta_\rho\leq1$ which
vanishes on $B_\rho(0)$, equals one outside $B_{2\rho}(0)$ and
satisfies $|\nabla\eta_\rho|\leq C\rho^{-1}$. Then
$\eta_\rho w_0\in H_0^1(D)$, and the same trace argument gives
$(\eta_\rho w_0)|_{U_0}\in H_0^1(U_0)\subset V_0(U_0)$. Moreover,
\begin{equation*}
 \int_D |x|^\al|\nabla(w_0-\eta_\rho w_0)|^2\df x
 \leq C\int_{B_{2\rho}(0)}
 \left(|x|^\al|\nabla w_0|^2+|x|^{\al-2}w_0^2\right)\df x
 \ra0
\end{equation*}
as $\rho\downarrow0$, by \eqref{12.16.20} and absolute continuity
of the integral. Since $\eta_\rho w_0\to w_0$ in $L^2(D)$, we obtain
\begin{equation}\label{12.16.22}
 w_0|_{U_0}\in V_0(U_0).
\end{equation}
By weak lower semicontinuity, disjointness of the supports,
\eqref{12.16.16}, \eqref{12.16.21} and \eqref{12.16.22},
\begin{equation*}
 \begin{aligned}
 \liminf_{\e\downarrow0}\la_1(\Om_\e;0)
 &\geq\int_D |x|^\al|\nabla u|^2\df x
 =\sum_{j=0}^{2N}\int_{U_j}|x|^\al|\nabla w_j|^2\df x\\
 &\geq\la_1(U_0;0)\|w_0\|_{L^2(D)}^2
       +F(R)\sum_{j=1}^{2N}\|w_j\|_{L^2(D)}^2\geq F(R)\|u\|_{L^2(D)}^2=F(R).
 \end{aligned}
\end{equation*}
Together with \eqref{12.16.19}, this proves \eqref{12.16.18}.

\textit{Step 4}. A uniform upper bound for boundary positions.

Set
\begin{equation*}
 d_*(x)=\min_{1\leq j\leq2N}|x-c_j|,\quad
 L=K- B_{\f{h}{2}}(0).
\end{equation*}
We claim that $d_*(x)<R$ for every $x\in K-\{0\}$.
On each closed outer ball, $d_*(x)\leq r<R$. On
$[0,c_j]-\{0\}$, $d_*(x)\leq R-|x|<R$.
For $0<s=|x|\leq h$, the choice of the centers gives
\begin{equation*}
 d_*(x)^2=R^2+s^2-2R\max_{1\leq i\leq N}|x_i|
 \leq R^2+s^2-\f{2Rs}{\sqrt N}<R^2
\end{equation*}
by \eqref{12.16.16}. The compactness of $L$ and continuity of $d_*$
give constants independent of $\e$,
\begin{equation*}
 D_0:=\max_{x\in L}d_*(x)<R,\quad
 R_*:=\f{R+D_0}{2}\in(r,R).
\end{equation*}
Take
\begin{equation}\label{12.16.23}
 0<\e<\min\left\{r,\f h2,\f{R-D_0}{2}\right\}.
\end{equation}
If $a\in\pt\Om_\e$, then $a\notin K$, so $|a|>h$ and $d_*(a)>r$.
Also, $\dist(a,K)\leq\e$ by \eqref{12.16.17}. Choose $y\in K$ with
$|a-y|\leq\e$. Since $|y|\geq|a|-\e>\f{h}{2}$, we have $y\in L$.
The function $d_*$ is $1$-Lipschitz, so
\begin{equation*}
 r<d_*(a)\leq d_*(y)+\e\leq D_0+\e<R_* .
\end{equation*}
Choose $j$ with $|a-c_j|=d_*(a)$. By domain monotonicity,
\eqref{12.16.15} and the strict increase of $F$ on $(r,\iy)$,
\begin{equation*}
 \la_1(\Om_\e;a)\leq\la_1(U_j;a)
 =F(d_*(a))\leq F(R_*)=:M<F(R).
\end{equation*}
This bound holds uniformly over the entire boundary, including the
junctions of the tubes with the balls.

\textit{Step 5}. Conclusion.

By \eqref{12.16.18}, for all sufficiently small $\e$ satisfying
\eqref{12.16.23} we have
\begin{equation*}
 \la_1(\Om_\e;0)>M\geq\max_{a\in\pt\Om_\e}\la_1(\Om_\e;a).
\end{equation*}
By Theorem~\ref{12.15.T1}, the eigenvalue attains its maximum
on $\ol{\Om_\e}$. The strict inequality places every maximizer
in $\Om_\e$.

Finally $Re_1,Re_2\in K\subset\Om_\e$, whereas their midpoint
$m=\f R2(e_1+e_2)$ satisfies
\begin{equation*}
 \dist(m,K)\geq\min\left\{\f R2,\f{R}{\sqrt2}-r\right\}>r>\e
\end{equation*}
because $R>4r$ and $h<r$. Thus $m\notin K_\e$, whence
$m\notin\Om_\e$. Taking $\Om=\Om_\e$ gives the required nonconvex domain.
\end{proof}

\begin{remark}\label{12.17.R1}
For $\al=0$ the first Dirichlet eigenvalue of the Laplacian is
independent of $a$. The weight $|x-a|^\al$ introduces a genuine
location problem for $0<\al<2$. In particular, \eqref{12.16.14}
rules out a general boundary maximum principle for smooth connected
domains. Continuity on $\ol\Om$ and the maximum principle show that
$a\mapsto\la_1(\Om;a)$ cannot be subharmonic on the domain constructed
above. The construction leaves the corresponding question for
convex domains, including balls, unresolved.

For this family, every choice of global maximizers $a_\e$ satisfies
$a_\e\to0$ as $\e\downarrow0$. Indeed, let $\mu$ be the first
Dirichlet eigenvalue of $-\Delta$ on $B_r(0)$. Comparing the weights
in the Rayleigh quotients yields
\begin{equation*}
 \sup_{0\leq s\leq r}F(s)\leq(2r)^\al\mu
 <(R-r)^\al\mu\leq F(R).
\end{equation*}
If some subsequence converged to $b\neq0$, then $b\in K$ by
\eqref{12.16.17}, so $d_*(b)<R$ by Step~4. Choose
$s_0\in(\max\{r,d_*(b)\},R)$. Along this subsequence,
$d_*(a_\e)<s_0$ eventually. Comparing with a nearest outer ball
and using Step~1 when $d_*(a_\e)>r$, we obtain
\begin{equation*}
 \la_1(\Om_\e;0)\leq\la_1(\Om_\e;a_\e)
 \leq\max\{(2r)^\al\mu,F(s_0)\}<F(R).
\end{equation*}
This contradicts \eqref{12.16.18}. Boundedness now gives the claimed
convergence. This argument does not establish that the origin itself
is a maximizer for any fixed $\e$.
\end{remark}

\section{Endpoint minima and a midpoint maximum on an interval}\label{S8}

The center of a ball is the unique minimizing position in dimensions
$N\geq2$ by Theorem~\ref{12.16.T1}. On an interval, the midpoint is
the unique maximizing position for $1\leq\al<2$. In this range the
energy space splits into independent spaces on the two sides of an
interior degeneracy point.

Let $D=(0,L)$, where $L>0$, and fix $0<\al<2$. For $a\in[0,L]$,
let $V_a(D)$ be the completion of $C_0^\iy(D)$ in the norm
\begin{equation}\label{12.17.1}
 \|u\|_{V_a(D)}^2=\|u\|_{L^2(D)}^2+q_a(u),\quad
 q_a(u)=\int_0^L |x-a|^\al |u'(x)|^2\df x.
\end{equation}
A Cauchy sequence in this norm converges in $L^2(D)$ and in $H^1$
on every subinterval separated from $a$. These local limits identify
the limit of the weighted derivatives almost everywhere. Thus the
completion embeds injectively into $L^2(D)$, and the derivative in
the extended form $q_a$ is taken on each component of $D-\{a\}$.
We set
\begin{equation*}
 \la_1(D;a)=\inf_{0\neq u\in V_a(D)}
 \f{q_a(u)}{\|u\|_{L^2(D)}^2}.
\end{equation*}

For $u\in C_0^\iy(D)$, integration by parts and the
Cauchy-Schwarz inequality give
\begin{equation*}
 \begin{aligned}
 \int_0^L u^2\df x
 &=-2\int_0^L(x-a)uu'\df x\\
 &\leq 2\left(\int_0^L|x-a|^{2-\al}u^2\df x\right)^{\f{1}{2}}
 [q_a(u)]^{\f{1}{2}}
 \leq 2L^{\f{2-\al}{2}}\|u\|_{L^2(D)}[q_a(u)]^{\f{1}{2}}.
 \end{aligned}
\end{equation*}
By density, we obtain the weighted Poincar\'e inequality
\begin{equation}\label{12.17.6}
 \int_0^L u^2\df x\leq 4L^{2-\al}q_a(u),
 \quad u\in V_a(D).
\end{equation}
In particular, $[q_a(u)]^{\f{1}{2}}$ is a norm uniformly equivalent in $a$
to the norm in \eqref{12.17.1}.

To prove compactness, consider either nonempty component of
$D-\{a\}$, of length $\ell$, and write $v(r)=u(a\pm r)$
for $0<r<\ell$ with the corresponding sign. Since the weight is
positive near the outer endpoint, $v(\ell)=0$ by approximation. Hence
\begin{equation*}
 |v(r)|^2\leq\left(\int_0^\ell s^\al |v'(s)|^2\df s\right)
                 \int_r^\ell s^{-\al}\df s .
\end{equation*}
Integrating over $0<r<\min\{\rho,\ell\}$, interchanging the order of
integration and summing over the components give
\begin{equation*}
 \int_{D\cap(a-\rho,a+\rho)}u^2\df x
 \leq q_a(u)\int_0^L\min\{\rho,s\}s^{-\al}\df s,
 \quad u\in V_a(D).
\end{equation*}
The last integral tends to zero as $\rho\downarrow0$ by dominated
convergence, since $\min\{\rho,s\}s^{-\al}\leq s^{1-\al}\in L^1(0,L)$.
Together with the Rellich compactness theorem away from $a$, this
proves that $V_a(D)\hra L^2(D)$ is compact for every $a\in[0,L]$.

For an interior degeneracy at the midpoint of $(-1,1)$, see
\cite[Proposition~2.3]{CFM} for the strongly degenerate spectrum. In their study of an inverse problem,
Cannarsa, Danesi and Doubova \cite{CDD} obtained the two families of
eigenvalues for a variable interior point in $(0,1)$ when $1\leq\al<2$.
We give a direct variational argument to treat interior and endpoint
positions in the same framework.

\Needspace{7\baselineskip}
Comparing the lowest eigenvalues of the two components determines
both extrema on the closed interval.
\begin{theorem}\label{12.17.T2}
 Let $1\leq\al<2$, and let $j_{\nu,1}$ denote the first positive zero
 of the Bessel function $J_\nu$ of the first kind. For $0\leq a\leq L$,
 \begin{equation*}
  \la_1(D;a)=c_\al\bigl(\max\{a,L-a\}\bigr)^{\al-2},
  \quad c_\al=\f{(2-\al)^2}{4}\,j_{\f{\al-1}{2-\al},1}^{\,2}.
 \end{equation*}
 In particular,
 \begin{alignat}{3}
  \min_{a\in[0,L]}\la_1(D;a)&=c_\al L^{\al-2},\quad 
  &\argmin_{a\in[0,L]}\la_1(D;a)&=\{0,L\},\label{12.17.2}\\
  \max_{a\in[0,L]}\la_1(D;a)&=2^{2-\al}c_\al L^{\al-2},\quad 
  &\argmax_{a\in[0,L]}\la_1(D;a)&=\left\{\f{L}{2}\right\}.\label{12.17.3}
 \end{alignat}
 The first eigenvalue has multiplicity two at $a=\f{L}{2}$ and is simple
 at every other position.
\end{theorem}

\begin{proof}
	We prove this theorem in three steps. 
	
 \textit{Step 1}. Decomposition of the energy space.
 
 For $\ell>0$, define
 \begin{equation*}
  \mc W_\al(0,\ell)=
  \left\{v\in L^2(0,\ell)\ \middle|
  \begin{array}{l}
   v\in H^1(\de,\ell)\ \text{for every }0<\de<\ell,\\
   r^{\f{\al}{2}}v'\in L^2(0,\ell),\quad v(\ell)=0
  \end{array}\right\},
  \quad Q_\ell(v)=\int_0^\ell r^\al |v'|^2\df r .
 \end{equation*}
 Equip this space with the norm
 $(\|v\|_{L^2(0,\ell)}^2+Q_\ell(v))^{\f{1}{2}}$.
 For $0<a<L$, we claim that $u\mapsto(u(a-\cdot),u(a+\cdot))$ gives
 an isometric identification
 \begin{equation}\label{12.17.4}
  V_a(D)\simeq\mc W_\al(0,a)\oplus\mc W_\al(0,L-a).
 \end{equation}
 For $a=0$ or $a=L$, there is a single component of length $L$.
 The changes of variables $r=a-x$ and $r=x-a$ split the squared
 $L^2$ norm and the energy into sums. The local convergence and the
 outer trace condition proved above therefore give an isometric
 embedding into the indicated space.

 To prove surjectivity, it suffices to show that $C_0^\iy(0,\ell)$ is
 dense in $\mc W_\al(0,\ell)$, since the smooth approximants on each
 side can be extended by zero independently. Truncation at heights
 $\pm M$ converges in the form norm as $M\ra\iy$ by dominated
 convergence. We may thus take $v$ bounded. For
 $0<\e<\min\{1,\ell\}$ set
 \begin{equation*}
  \eta_\e(r)=
  \begin{cases}
   0,&0<r\leq\e^2,\\
   \f{\log r-2\log \e}{-\log\e},&\e^2<r<\e,\\
   1,&\e\leq r<\ell .
  \end{cases}
 \end{equation*}
 Since $\al\geq1$,
 \begin{equation*}
  \int_0^\ell r^\al|\eta_\e'|^2\df r
  =\f{1}{\log^2\e}\int_{\e^2}^\e r^{\al-2}\df r
  \leq\f{\e^{\al-1}}{-\log\e }\ra0 .
 \end{equation*}
 Consequently, $\eta_\e v\ra v$ in $L^2(0,\ell)$ and
 \begin{equation*}
  Q_\ell(v-\eta_\e v)\leq 2\int_0^\e r^\al|v'|^2\df r
  +2\|v\|_\iy^2\int_0^\ell r^\al|\eta_\e'|^2\df r\ra0 .
 \end{equation*}
 Each $\eta_\e v$ belongs to $H_0^1(0,\ell)$ and hence admits smooth
 compactly supported approximations in the form norm. This proves
 \eqref{12.17.4} and the corresponding identification at the endpoints.

\textit{Step 2}. The first eigenvalue on one component.

 The spectral problem with a strongly degenerate endpoint has a
 Bessel representation, as in \cite{CannarsaStrong}. We derive the
 first eigenpair here to make the role of the endpoint condition explicit.
 A weak eigenfunction in $\mc W_\al(0,\ell)$ satisfies
 \begin{equation}\label{12.17.5}
  -(r^\al v')'=\mu v\mbox{ in }(0,\ell),\quad
  \lim_{r\downarrow0}r^\al v'(r)=0,\quad v(\ell)=0 .
 \end{equation}
 Indeed, $p=r^\al v'$ belongs to $L^2(0,\ell)$ and $p'=-\mu v$
 in distributions. Hence $p\in H^1(0,\ell)$. If $p(0)\neq0$, then
 $Q_\ell(v)=\int_0^\ell r^{-\al}|p|^2\df r=\iy$, a contradiction.

 Put $\kappa=\f{2-\al}{2}$, $\be_1=\f{\al-1}{2}$ and
 $\nu_1=\f{\be_1}{\kappa}$. Define
 \begin{equation*}
  U_\ell(r)=r^{-\be_1}J_{\nu_1}\!\left(
   j_{\nu_1,1}(r\ell^{-1})^\kappa\right),\quad
  \mu_\ell=\kappa^2j_{\nu_1,1}^{\,2}\ell^{\al-2}.
 \end{equation*}
 The Bessel equation gives $-(r^\al U_\ell')'=\mu_\ell U_\ell$.
 By the choice of the first zero, $U_\ell>0$ on $(0,\ell)$ and
 $U_\ell(\ell)=0$. Since $\kappa\nu_1=\be_1$, the power series for
 $J_{\nu_1}$ gives, including the case $\al=1$,
 \begin{equation*}
  U_\ell(r)=A_\ell+O(r^{2-\al}),\quad
  U_\ell'(r)=O(r^{1-\al})\quad(r\downarrow0),\quad A_\ell>0 .
 \end{equation*}
 Thus $U_\ell\in\mc W_\al(0,\ell)$. The weak equation extends
 by density to all tests in this space, so
 $Q_\ell(U_\ell)=\mu_\ell\|U_\ell\|_2^2$. For
 $\vp\in C_0^\iy(0,\ell)$, testing with $\vp^2U_\ell^{-1}$ gives
 \begin{equation*}
  Q_\ell(\vp)-\mu_\ell\|\vp\|_2^2
  =\int_0^\ell r^\al U_\ell^2
  \left|\left(\f{\vp}{U_\ell}\right)'\right|^2\df r\geq0 .
 \end{equation*}
 The inequality extends by density to $\mc W_\al(0,\ell)$.
 Hence $\mu_\ell=c_\al\ell^{\al-2}$ is the first eigenvalue.
 It is simple because a solution vanishing at the regular endpoint
 $\ell$ is uniquely determined by its derivative there.

\textit{Step 3}. Optimal positions.

 For $0<a<L$, write $u=(v_-,v_+)$ as in \eqref{12.17.4}. Then
 \begin{equation*}
  \begin{aligned}
   q_a(u)&=Q_a(v_-)+Q_{L-a}(v_+) \geq\mu_a\|v_-\|_2^2+\mu_{L-a}\|v_+\|_2^2
          \geq\min\{\mu_a,\mu_{L-a}\}\|u\|_2^2 .
  \end{aligned}
 \end{equation*}
 Taking a first eigenfunction on a component of maximal length and
 zero on the other gives equality. At either endpoint the eigenvalue
 is $\mu_L$. Since $\ell\mapsto\mu_\ell$ is strictly decreasing, the
 formula for $\la_1(D;a)$ and \eqref{12.17.2}-\eqref{12.17.3} follow.
 For unequal lengths, equality forces the shorter component to vanish.
 At $a=\f{L}{2}$, the two one-dimensional first eigenspaces form a direct
 sum of dimension two. We prove the theorem. 
\end{proof}

\begin{remark}\label{12.17.R2}
 For $1\leq\al<2$, the cutoff estimate in Step~1 shows that the
 degeneracy point has zero weighted capacity. At a degenerate endpoint,
 the completion in \eqref{12.17.1} imposes no trace condition. In fact,
 $U_L(0+)=A_L>0$, while the flux vanishes as in \eqref{12.17.5}.
 At an interior degeneracy point the two components need not have
 matching values. Each eigenfunction has zero flux on each side.
 At the midpoint the two simple eigenvalue branches cross, and
 $f(a)=\la_1(D;a)$ satisfies
 \begin{equation*}
  f'_-\left(\f{L}{2}\right)=(2-\al)c_\al\left(\f{L}{2}\right)^{\al-3}=-f'_+\left(\f{L}{2}\right)>0 .
 \end{equation*}
 Thus the position function fails to be differentiable at its
 unique global maximizer.
\end{remark}

\begin{remark}
 Two facts enter the decomposition \eqref{12.17.4}. Removing an
 interior point disconnects an interval, and the cutoff cost tends to
 zero for $\al\geq1$. For $0<\al<1$ the two traces must agree. Indeed,
 for $0<x<a<y<L$ and $u\in C_0^\iy(D)$,
 \begin{equation*}
  |u(y)-u(x)|^2\leq q_a(u)\int_x^y |s-a|^{-\al}\df s .
 \end{equation*}
 The integral tends to zero as $x,y\ra a$, and the estimate extends
 by local $H^1$ convergence. In dimensions $N\geq2$, removing one
 interior point preserves connectedness, as used in
 Proposition~\ref{12.15.P1}.
\end{remark}

\section{Uniformly elliptic regularization and optimal positions}\label{S9}

We return to a bounded connected domain $\Om\subset\R^N$ with
$N\geq2$ and $0<\al<2$. For $\e>0$ and $a\in\R^N$, set
\begin{equation*}
 w_{a,\e}(x)=(|x-a|^2+\e^2)^{\f{\al}{2}},\quad
 q_{a,\e}(u,v)=\int_\Om w_{a,\e}\nabla u\cdot\nabla v\df x .
\end{equation*}
Write $q_{a,\e}(u)=q_{a,\e}(u,u)$ and define
\begin{equation*}
 \begin{aligned}
  f_\e(a)&=\la_{1,\e}(\Om;a)
  =\inf_{u\in H_0^1(\Om),\|u\|_2=1}q_{a,\e}(u),
  &&a\in\R^N,\\
  f(a)&=\la_1(\Om;a),&&a\in\ol\Om .
 \end{aligned}
\end{equation*}
Here $\|\cdot\|_2$ denotes the $L^2(\Om)$ norm. We optimize over
$\ol\Om$, but extending $f_\e$ to $\R^N$ allows us to take its
gradient at boundary points. For fixed $\e>0$, the forms have the
common domain $H_0^1(\Om)$ and are uniformly elliptic for $a\in\ol\Om$,
since
\begin{equation*}
 \e^\al\leq w_{a,\e}(x)
 \leq\bigl((\diam\Om)^2+\e^2\bigr)^{\f{\al}{2}},\quad x\in\Om .
\end{equation*}

\Needspace{7\baselineskip}
Uniform convergence allows the position to vary with $\e$ in both
optimization problems.
\begin{theorem}\label{12.17.T3}
 As $\e\downarrow0$,
 \begin{equation}\label{12.17.7}
  \de_\e:=\sup_{a\in\ol\Om}
  |\la_{1,\e}(\Om;a)-\la_1(\Om;a)|\ra0 .
 \end{equation}
 The minimum and maximum of $f_\e$ on $\ol\Om$ converge to
 $\la_*(\Om)$ and $\la^*(\Om)$, respectively. Every accumulation
 point of global minimizers of $f_\e$ as $\e\downarrow0$ is a global
 minimizer of $f$, and the analogous assertion holds for global
 maximizers.
\end{theorem}

\begin{proof}
 For $0<\e'\leq\e$, comparison of the weights and the inclusion
 $H_0^1(\Om)\subset V_a$ yield
 \begin{equation*}
  f(a)\leq f_{\e'}(a)\leq f_\e(a),\quad a\in\ol\Om .
 \end{equation*}
 Fix $a\in\ol\Om$ and $\eta>0$. By density, choose
 $\vp\in C_0^\iy(\Om)$ with $\|\vp\|_2=1$ and
 $q_a(\vp)\leq f(a)+\eta$. Testing with $\vp$ gives
 \begin{equation*}
  \limsup_{\e\downarrow0}f_\e(a)
  \leq\lim_{\e\downarrow0}q_{a,\e}(\vp)
  =q_a(\vp)\leq f(a)+\eta .
 \end{equation*}
 Letting $\eta\downarrow0$ proves $f_\e(a)\downarrow f(a)$.

 For fixed $\e>0$, as $b\ra a$,
 \begin{equation*}
  \left\|\f{w_{b,\e}}{w_{a,\e}}-1\right\|_\iy
  \leq \e^{-\al}\|w_{b,\e}-w_{a,\e}\|_\iy\ra0 .
 \end{equation*}
 Comparison of the Rayleigh quotients gives continuity of $f_\e$.
 Since $f$ is continuous by Theorem~\ref{12.15.T1}, Dini's theorem
 on $\ol\Om$ gives $\de_{\f{1}{n}}\ra0$. For $0<\e\leq\f{1}{n}$,
 monotonicity yields $0\leq\de_\e\leq\de_{\f{1}{n}}$, proving \eqref{12.17.7}.

 The errors in both extreme values are at most $\de_\e$. If
 $\e_n\ra0^+$ and $a_n$ minimizes $f_{\e_n}$ with $a_n\ra a$, then
 \begin{equation*}
  f(a)=\lim_{n\ra\iy}f_{\e_n}(a_n)
      =\lim_{n\ra\iy}\min_{\ol\Om}f_{\e_n}
      =\min_{\ol\Om}f .
 \end{equation*}
 The same argument applies to maximizers.
\end{proof}

\begin{remark}\label{12.17.R3}
 If $f$ has a unique global minimizer, every choice of minimizers of
 $f_\e$ converges to it. If all global minimizers of $f$ lie in
 $\Om$, as in Theorem~\ref{12.15.T2}, the minimizers of $f_\e$ stay
 a uniform positive distance from $\pt\Om$ for small $\e$.
 Otherwise a subsequence would converge to a boundary minimizer.
 Both statements apply equally to maximizers.

 Uniform convergence alone does not ensure convergence of the
 gradients. For instance, the proof of \eqref{12.17.7} also applies
 on the interval in Theorem~\ref{12.17.T2} for $1\leq\al<2$,
 where the limit is continuous but fails to be differentiable at
 the midpoint.
\end{remark}

\Needspace{7\baselineskip}
The second variation separates the curvature of the weight from the
contribution of the varying eigenfunction.
\begin{proposition}\label{12.17.T4}
 For fixed $\e>0$, $f_\e$ is smooth on $\R^N$. Let $u_{a,\e}$ be
 the positive first eigenfunction of the regularized problem,
 normalized in $L^2(\Om)$. Then
 \begin{equation}\label{12.17.8}
  \nabla_a f_\e(a)
  =\al\int_\Om(a-x)(|x-a|^2+\e^2)^{\f{\al-2}{2}}
         |\nabla u_{a,\e}|^2\df x .
 \end{equation}
 At a fixed $a$, let $\{(\la_k,u_k)\}_{k\geq1}$ be an eigensystem
 of the regularized problem, with $u_1=u_{a,\e}$, the eigenvalues
 in nondecreasing order and $\{u_k\}_{k\geq1}$ a real orthonormal
 basis of $L^2(\Om)$. For $h\in\R^N$, write
 $w_h=D_a w_{a,\e}[h]$ and $w_{hh}=D_a^2w_{a,\e}[h,h]$. Then
 \begin{equation}\label{12.17.9}
  D_a^2 f_\e(a)[h,h]=\int_\Om w_{hh}|\nabla u_1|^2\df x
  -2\sum_{k=2}^\iy
  \f{\left|\int_\Om w_h\nabla u_1\cdot\nabla u_k\df x\right|^2}
    {\la_k-\la_1}.
 \end{equation}
\end{proposition}

\begin{proof}
 The forms depend smoothly on $a$ in the norm of bounded bilinear
 forms on $H_0^1(\Om)$. Uniform ellipticity and connectedness imply
 simplicity of the first eigenvalue. The implicit function argument
 in Proposition~\ref{12.15.P2}, now with a fixed $L^2$ inner product,
 gives a smooth local branch of normalized first eigenpairs.
 Positivity fixes the sign of the eigenfunction.

 Write $q=q_{a,\e}$, let $(\cdot,\cdot)_2$ denote the $L^2$ inner
 product, and set
 \begin{equation*}
  \dot u=D_a u_{a,\e}[h]
  =\left.\f{\df}{\df t}u_{a+th,\e}\right|_{t=0}\in H_0^1(\Om).
 \end{equation*}
 Differentiating the normalization gives $(\dot u,u_1)_2=0$.
 Since $q(u_1,\dot u)=\la_1(u_1,\dot u)_2=0$, we obtain
 \begin{equation*}
  D_a f_\e(a)[h]=\int_\Om w_h|\nabla u_1|^2\df x+2q(u_1,\dot u)
               =\int_\Om w_h|\nabla u_1|^2\df x ,
 \end{equation*}
 which gives \eqref{12.17.8}. Differentiation of the weak equation
 against a fixed $\vp\in H_0^1(\Om)$ yields
 \begin{equation*}
  q(\dot u,\vp)-\la_1(\dot u,\vp)_2
  =D_a f_\e(a)[h](u_1,\vp)_2
   -\int_\Om w_h\nabla u_1\cdot\nabla\vp\df x .
 \end{equation*}
 Differentiating the first variation again and using this identity
 with $\vp=\dot u$ gives
 \begin{equation*}
  \begin{aligned}
   D_a^2 f_\e(a)[h,h]
   &=\int_\Om w_{hh}|\nabla u_1|^2\df x
    +2\int_\Om w_h\nabla u_1\cdot\nabla\dot u\df x\\
   &=\int_\Om w_{hh}|\nabla u_1|^2\df x
    -2\bigl(q(\dot u,\dot u)-\la_1\|\dot u\|_2^2\bigr).
  \end{aligned}
 \end{equation*}
 Taking $\vp=u_k$ for $k\geq2$ in the differentiated weak equation
 and using $q(\dot u,u_k)=\la_k(\dot u,u_k)_2$ gives
 \begin{equation*}
  (\la_k-\la_1)(\dot u,u_k)_2
  =-\int_\Om w_h\nabla u_1\cdot\nabla u_k\df x .
 \end{equation*}
 The functions $u_k\la_k^{-\f{1}{2}}$ form an orthonormal basis of
 $H_0^1(\Om)$ for the inner product $q$, since $q$-orthogonality to
 all of them implies $L^2$-orthogonality to every $u_k$.
 Parseval's identity in the two spaces yields
 \begin{equation*}
  q(\dot u,\dot u)-\la_1\|\dot u\|_2^2
  =\sum_{k=2}^\iy(\la_k-\la_1)|(\dot u,u_k)_2|^2<\iy .
 \end{equation*}
 Substitution proves \eqref{12.17.9} and the convergence of the series.
\end{proof}

\begin{remark}\label{12.17.R4}
 For fixed $u\in C_0^\iy(\Om)$,
 \begin{equation*}
  \De_a q_a(u)=\al(N+\al-2)
  \int_\Om |x-a|^{\al-2}|\nabla u|^2\df x\geq0 .
 \end{equation*}
 Indeed, $|x|^{\al-2}$ is locally integrable, and the flux of
 $\nabla |x|^\al$ through a sphere of radius $\rho$ is
 $O(\rho^{N+\al-2})$. Thus the distributional Laplacian has no
 point mass at the origin. Taking the infimum over normalized test
 functions can destroy subharmonicity.

 For $1\leq\al<2$, $w_{a,\e}(x)$ is convex in $a$, but the second
 term in \eqref{12.17.9} can outweigh the first. Indeed, for each
 $0<\al<2$, take the smooth domain in \eqref{12.16.14}. Since
 $0\leq f_\e-f\leq\de_\e$, we have
 \begin{equation*}
  f_\e(0)-\max_{\pt\Om}f_\e
  \geq f(0)-\max_{\pt\Om}f-\de_\e>0
 \end{equation*}
 for sufficiently small $\e$ by \eqref{12.17.7}. The maximum
 principle implies that $\De_a f_\e<0$ somewhere in $\Om$, so the
 Hessian has a negative direction there.
\end{remark}

\Needspace{7\baselineskip}
On compact subsets of the interior, the weighted gradient estimate
from Lemma~\ref{12.16.L1} also yields a rate of convergence for the
position gradients.
\begin{proposition}\label{12.17.P1}
 For every compact set $K\subset\Om$ there exists $C_K>0$ such that,
 for all sufficiently small $\e>0$,
 \begin{equation*}
  0\leq f_\e(a)-f(a)\leq C_K\e^2,\quad
  |\nabla_a f_\e(a)-\nabla_a f(a)|\leq C_K\e,\quad a\in K .
 \end{equation*}
 In particular, $f_\e\ra f$ in $C^1_{\mathrm{loc}}(\Om)$.
\end{proposition}

\begin{proof}
 Let $u_a$ be the nonnegative normalized first eigenfunction for $f(a)$.
 Theorem~\ref{12.15.T1} bounds $f$ on $\ol\Om$, and
 Lemma~\ref{12.16.L1} gives $u_a\in H_0^1(\Om)$ and
 \begin{equation*}
  M_a:=\int_\Om |x-a|^{\al-2}|\nabla u_a|^2\df x,\quad
  \sup_{a\in K}M_a<\iy .
 \end{equation*}
 Define
 \begin{equation*}
  M_{a,\e}=\int_\Om (|x-a|^2+\e^2)^\f{\al-2}{2}
                 |\nabla u_{a,\e}|^2\df x .
 \end{equation*}
 For $s>0$ and $p=\f{\al}{2}\in(0,1)$, concavity gives
 \begin{equation*}
  p\e^2(s+\e^2)^{p-1}\leq(s+\e^2)^p-s^p\leq p\e^2s^{p-1}.
 \end{equation*}
 Since $q_a(u_{a,\e})\geq f(a)$ and $q_{a,\e}(u_a)\geq f_\e(a)$,
 applying these bounds with $s=|x-a|^2$ yields
 \begin{equation}\label{12.17.10}
  p\e^2 M_{a,\e}\leq f_\e(a)-f(a)\leq p\e^2M_a .
 \end{equation}
 This proves the first estimate and gives $M_{a,\e}\leq M_a$.

 For $a\in K$ and small $z\in\R^N$, test the regularized Rayleigh
 quotient at $a+z$ with $u_{a,\e}$. The tangent line inequality for
 $s^p$ at $s=|x-a|^2+\e^2$ and \eqref{12.17.8} give
 \begin{equation*}
  f_\e(a+z)\leq f_\e(a)+\nabla_a f_\e(a)\cdot z+pM_{a,\e}|z|^2 .
 \end{equation*}
 By Proposition~\ref{12.15.P2}, $f$ has bounded Hessian on a compact
 neighborhood of $K$ in $\Om$. Hence
 \begin{equation*}
  f(a+z)\geq f(a)+\nabla_a f(a)\cdot z-C_K|z|^2 .
 \end{equation*}
 Combining these inequalities with $f\leq f_\e$ and
 \eqref{12.17.10} yields
 \begin{equation*}
  (\nabla_a f(a)-\nabla_a f_\e(a))\cdot z
  \leq C_K(\e^2+|z|^2).
 \end{equation*}
 Taking $z=\pm\e h$ for each unit vector $h$ proves the gradient
 estimate.
\end{proof}

\section{Questions for further geometric analysis}\label{S10}

Let $N\geq2$ and $0<\alpha<2$. Theorem~\ref{12.15.T1} ensures that
$a\mapsto\lambda_1(\Omega;a)$ attains both extrema on
$\overline\Omega$. For minimization, the supporting halfspace
argument excludes boundary points under the hypotheses of
Theorem~\ref{12.15.T2}, and Theorem~\ref{12.16.T1} identifies the
center as the unique minimizer on a ball. For maximization, the
example in \eqref{12.16.14} shows that all global maximizers can lie
in the interior of a smooth connected nonconvex domain.

\begin{question}[Maximization on a ball]\label{12.18.Q1}
By Remark~\ref{12.16.R1}, there is a continuous function
$\Lambda\colon[0,R]\to\mathbb R$ such that
$\lambda_1(B_R(0);a)=\Lambda(|a|)$. Is $\Lambda$ strictly increasing
on $[0,R]$? Even without strict monotonicity, does the weaker inequality
\begin{equation*}
\Lambda(s)<\Lambda(R) \text{ for all }0\leq s<R
\end{equation*}
hold? By rotational invariance, the latter is equivalent to the set
of global maximizers being exactly $\partial B_R(0)$.
\end{question}

\begin{question}[Maximization on convex domains]\label{12.18.Q2}
If $\Omega$ is a bounded convex domain of class $C^2$, does every
global maximizer lie on $\partial\Omega$? If convexity alone is
insufficient, which additional geometric hypotheses ensure this
conclusion?
\end{question}

The flux balance \eqref{12.15.27} holds at every interior stationary
point. To distinguish a maximum from a minimum, one needs further
information about the variation of the eigenvalue with the position.

\begin{question}[Quantitative stability of minimizers]\label{12.18.Q3}
Suppose that $a_*$ is the unique minimizing position in $\overline\Omega$.
Which geometric conditions yield a quadratic lower bound
\begin{equation*}
\lambda_1(\Omega;a)-\lambda_1(\Omega;a_*)\geq c|a-a_*|^2 \text{ for all } a\in\overline\Omega
\end{equation*}
with $c>0$? On a ball, what is the largest admissible constant as a
function of $N$, $\alpha$ and $R$? More generally, how far can a
minimizer move under a small $C^1$ deformation of the domain or a
small change in $\alpha$?
\end{question}

\paragraph{Numerical approximation.}
A numerical study should include both interior and boundary positions.
For a fixed conforming Galerkin space, the regularized Rayleigh
quotient leads to a generalized matrix eigenvalue problem. Formula
\eqref{12.17.8} gives the gradient of the continuous regularized
eigenvalue. With exact assembly and a position-independent basis,
the same formula holds for a simple discrete first eigenvalue with
the corresponding $L^2$-normalized discrete eigenfunction.
Theorem~\ref{12.17.T3} controls the limit as
$\e\downarrow0$ for the continuous problem. A numerical
error estimate must also account for the approximation of the
eigenfunctions and the search over admissible positions.

\begingroup
\small
\phantomsection

\endgroup
\end{document}